\documentclass{article}

\usepackage[a4paper, total={6in, 8in}]{geometry}
\usepackage{emptypage}
\usepackage[utf8]{inputenc}
\usepackage[T1]{fontenc}
\usepackage{lmodern}
\usepackage[english]{babel}
\usepackage{amsmath, amssymb}
\usepackage{amsthm}
\usepackage{longtable}
\usepackage{placeins}
\usepackage[font=small,labelfont=bf]{caption}

\usepackage{enumerate}
\usepackage{xcolor}
\RequirePackage[colorlinks,allcolors=blue]{hyperref}
\RequirePackage{graphicx}
\usepackage[nottoc]{tocbibind}
\usepackage{svg}

\usepackage{titlesec}
\DeclareUnicodeCharacter{FB00}{ff}
\titleformat{\section}{\large\bfseries}{\thesection}{1em}{}

\usepackage[round]{natbib} 

\newtheorem{theorem}{Theorem}
\newtheorem{lemma}{Lemma}
\newtheorem{corollary}{Corollary}
\newtheorem{proposition}{Proposition}

\theoremstyle{definition}

\theoremstyle{remark}
\newtheorem{remark}{Remark}
\newtheorem*{remark*}{Remark}

\numberwithin{equation}{section}

\title{The Empirical Process of Strongly Mixing Data}
\date{\today}
\author{Jérôme Dedecker\thanks{Universit\'e Paris Cit\'e, UMR CNRS 8145, Laboratoire MAP5, 75006, Paris, France, \href{mailto:jerome.dedecker@u-pariscite.fr}{jerome.dedecker@u-pariscite.fr}} \and Marius Kroll\thanks{Faculty of Mathematics, Ruhr-Universität Bochum, 44780 Bochum, Germany, \href{mailto:marius.kroll@rub.de}{marius.kroll@rub.de}} \and Florence Merlevède\thanks{LAMA, Univ Gustave Eiﬀel, Univ Paris Est Cr\'eteil, UMR 8050 CNRS, F-77454 Marne-La-Vall\'ee, France, \href{mailto:florence.merlevede@univ-eiffel.fr}{florence.merlevede@univ-eiffel.fr}} \and Martin Wendler\thanks{Otto-von-Guericke Universit\"at, 39124 Magdeburg, Germany, \href{mailto:martin.wendler@ovgu.de}{martin.wendler@ovgu.de}}}
\begin{document}
\maketitle

\vspace{-2mm}
\begin{abstract}
  We prove convergence of the empirical process indexed in potentially unbounded function classes under an entropy condition with bracketing. The observations constituting the empirical process are assumed to be generated by a strictly stationary and strongly mixing process with geometric mixing rate. As a special case, we obtain convergence of the weighted multivariate empirical process for strictly stationary and strongly mixing data. We also prove equivalence of the convergence of the empirical process and its sequential version for arbitrary function classes under an optimal strong mixing condition.\\[2mm]
 \end{abstract}

\medskip

\section{Introduction}
Let $(X_k)_{k \in \mathbb{N}}$ be a strictly stationary sequence of random variables with values in a Polish space $\mathcal{X}$ and marginal distribution $P$. As usual, we write $\mathbb{L}_p(P)$ for the space of equivalence classes under $P$-a.s.\@ equality of Borel measurable functions $f : \mathcal{X} \to \mathbb{R}$ such that $\int |f|^p ~\mathrm{d}P < \infty$. If $\mathcal{F}$ is
a subclass of $\mathbb{L}_1(P)$,
we define the empirical process
$G_n = [G_n(f)]_{f \in \mathcal{F}}$
of the sequence $(X_k)_{k \in \mathbb{N}}$ by the identity
\begin{equation}\label{def:empirical}
G_n(f)= \frac{1}{\sqrt n} \sum_{k=1}^n \left\{f(X_k) - \mathbb{E}f(X_k)\right\}.
\end{equation}
We understand $G_n$ as a random element of $\ell^\infty(\mathcal{F})$, the Banach space of all bounded real-valued functions on $\mathcal{F}$ equipped with the supremum norm. It is known that, under certain assumptions on the sample generating process $(X_k)_{k \in \mathbb{N}}$ and the complexity of the function class $\mathcal{F}$, $G_n$ obeys a Donsker-type invariance principle; that is, $G_n \rightsquigarrow G$ in $\ell^\infty(\mathcal{F})$ for some tight mean-zero Gaussian process $G$. Here and throughout the article, $\rightsquigarrow$ denotes weak convergence in the sense of Hoffmann-J{\o}rgensen, i.e.\@ $G_n \rightsquigarrow G$ if and only if
$$
\mathbb{E}^* f(G_n) \xrightarrow[n \to \infty]{} \mathbb{E}f(G)
$$
for any bounded and continuous $f : \ell^\infty(\mathcal{F}) \to \mathbb{R}$, where $\mathbb{E}^*$ denotes outer expectation \citep[the standard reference for this theory of weak convergence is][]{vandervaart_wellner:1996}.
One of the most significant results of this type was proven by \cite{ossiander:1987}: when the sequence $(X_k)_{k \in \mathbb{N}}$ is independent and identically distributed (i.i.d.) then $G_n$ converges weakly to a Gaussian process $G$ provided the following entropy with bracketing condition is satisfied:
\begin{equation}\label{cond:Ossiander}
 \int_0^1  \sqrt{H_{[\,]}(t, {\mathcal F}, \|\cdot\|_{2})} ~\mathrm{d}t < \infty \, ,
\end{equation}
where $H_{[\,]}(t, \mathcal{F}, \|\cdot\|_2) = \log N_{[\,]}(t, \mathcal{F}, \|\cdot\|_2)$ and $N_{[\,]}(t, \mathcal{F}, \|\cdot\|_2)$ denotes the covering number of $\mathcal{F}$ with bracketing with respect to the $\mathbb{L}_2(P)$-norm $\|\cdot\|_2$. This in turn is defined as the minimal number of sets of the form $[l,u] := \{f \in \mathcal{F} ~|~ l \leq f \leq u \land \|u-l\|_2 \leq t\}$ -- which are called $t$-brackets with respect to $\|\cdot\|_2$ -- needed to cover $\mathcal{F}$. The quantity $H_{[\,]}(t, \mathcal{F}, \|\cdot\|_2)$ is called the entropy of $\mathcal{F}$ with bracketing.
 As recalled for instance in the introduction of \cite{doukhan_massart_rio:1995}, the entropy condition \eqref{cond:Ossiander} is appropriate, as it is close to \cite{Dudley:1984} entropy condition (without bracketing) ensuring the stochastic equicontinuity of the limiting Gaussian process $G$. We also refer the reader to Section 6 of the paper by \cite{Pollard:2002} for a detailed and comprehensive history of the entropy conditions for empirical processes, as well as the adaptive truncation method developed by the Seattle group (Alexander, Bass,  Ossiander and Pyke). 

\cite{doukhan_massart_rio:1995} extended Ossiander’s result to the case of $\beta$-mixing sequences.  They showed that $G_n$ converges weakly to a Gaussian process $G$ under the assumption that the $\beta$-mixing coefficients of $(X_k)_{k \in \mathbb{N}}$ are summable, and that Ossiander’s entropy condition \eqref{cond:Ossiander} is satisfied for a norm involving the $\beta$-mixing rate. In particular, if $\beta (k) = 0 $ for $k \geq m + 1$ (the $m$-dependent case), the  condition of \cite{doukhan_massart_rio:1995} is exactly condition \eqref{cond:Ossiander}.  When $\beta(k)$ decreases geometrically and the envelope function $F$ of the class ${\mathcal F}$ is
an element of $\mathbb{L}_p(P)$ for some $p > 2$, the  condition of \cite{doukhan_massart_rio:1995} is satisfied as soon as
\begin{equation}\label{dmrG}
 \int_0^1 \left(1+ |\log t | \right )\sqrt{H_{[\,]}(t, {\mathcal F}, \|\cdot\|_{2})} ~\mathrm{d}t < \infty \, .
\end{equation}

In the $\alpha$-mixing case, \cite{AndrewsPollard:1994} proposed conditions involving the arithmetic decay rate of the coefficients and the bracketing numbers of ${\mathcal F}$ for a class of bounded functions. These results were subsequently improved and generalized to the unbounded case by \cite{BenHariz:2005}. In those reference, convergence is established in terms of an integral condition on the bracketing numbers $N_{[\,]}$ instead of the entropies $H_{[\,]} = \log N_{[\,]}$. This is restrictive when the bracketing numbers of the function class $\mathcal{F}$ grow too quickly as $t \downarrow 0$.

\cite{BenHariz:2005} also considered the case where the mixing rate is geometric and ${\mathcal F}$ is a class of bounded functions. He gave a condition in terms of entropy with bracketing in ${\mathbb L}_1(P)$, which we recall in Remark \ref{rem:BH}. In the same remark, we indicate how Ben Hariz’s condition can be improved, based on the result of the present paper. For geometrically $\alpha$-mixing sequences, none of the conditions presented in \cite{AndrewsPollard:1994} or \cite{BenHariz:2005} allow us to derive the correct regularity conditions for compact classes of smooth functions in $\mathbb{R}^d$ that guarantee the weak convergence of $G_n$ to a Gaussian process $G$ (see  Remark \ref{rk:norms} to understand how our results apply to such classes).

In this article, we consider the case of $\alpha$-mixing sequences with geometric decay of the mixing coefficients. In this context, we provide in Theorem \ref{thm:empirical_process_main_result} an entropy condition similar to that stated by \cite{doukhan_massart_rio:1995}. In particular (see Corollary \ref{cor:empirical_process_corollary}), this condition holds when the envelope function $F$ of ${\mathcal F}$ is
an element of $\mathbb{L}_p(P)$ for some $p > 2$, and 
\begin{equation}\label{dmrGbis}
 \int_0^1 \left(1+ (\log t )^2 \right )\sqrt{H_{[\,]}(t, {\mathcal F}, \|\cdot\|_{2})} ~\mathrm{d}t < \infty \, .
\end{equation}To prove our result, we first establish a Rosenthal inequality for bounded functions of geometrically $\alpha$-mixing sequences (based on a result by \cite{MPR:2009} -- see Proposition \ref{prop:Rosenthalgeo}), which can then be used in the adaptive truncation procedure of \cite{doukhan_massart_rio:1995} \citep[itself inspired by][]{ossiander:1987}.

Our second important result concerns the sequential empirical process. We show that, under the same entropy condition (along with a mild measurability condition), the sequential empirical process converges weakly to a Gaussian process in $\ell^\infty([0,1] \times \mathcal{F})$ (see Corollary \ref{K-process}). This is a consequence of a very general result (Theorem \ref{thm:kiefer_equivalence}) that also allows us to deduce the convergence of the sequential empirical process under the entropy condition of \cite{doukhan_massart_rio:1995} (see Remark \ref{Rq-DMR-Kiefer}). The proof of Theorem \ref{thm:kiefer_equivalence} -- which relies on an Ottaviani-type inequality for $\alpha$-mixing sequences -- is inspired by that of \cite{buecher:2015} for the class of quadrants of ${\mathbb R}^d$.

Finally, we apply our general results to obtain convergence of the weighted empirical process $Z_n$, defined by $Z_n(x) = G_n(\textbf{1}_{[0,x]})/q(x)$ for $[0,1]^d$-valued data and an appropriate weight function $q$ (Theorem \ref{thm:weighted}). Convergence of $Z_n$ is also obtained in a sequential manner (Corollary \ref{cor:weighted_sequential}). The weighted empirical process (sequential or non-sequential) often features in statistical applications, and we give one example from change point analysis where a procedure based on the weighted empirical process outperforms its non-weighted counterpart.

Let us now recall why geometrically $\alpha$-mixing sequences include so many interesting examples: First, $\alpha$-mixing is the least restrictive of the five common types of mixing \citep[see, for example][Chapter 3]{bradley_vol_1}. In particular, the class of geometrically $\alpha$-mixing sequences includes geometrically ergodic Markov chains (which are geometrically $\beta$-mixing) as well as $\rho$-mixing Markov chains \citep[recall that a stationary, $\rho$-mixing Markov chain has a spectral gap in ${\mathbb L}_2$, hence the geometric decay of the coefficients; see][Chapter 7, Theorem 7.5]{bradley_vol_1}.
Examples of $\rho$-mixing but not $\beta$-mixing Markov chains are given in \cite{Rosen:1971} (pages 214-215) and \cite{bradley_vol_1} (see Chapter 7, Example 7.16). Among geometrically $\rho$-mixing sequences, we can also mention stationary Gaussian processes  whose spectral density has an analytic extension on a strip containing the real line (see \cite{IbragiRoza:1978}, Chapter 5, Theorem 9). Finally, any instantaneous function (i.e.\@ $Z_k = f(X_k, Y_k)$ for some $f$) of two independent
$\alpha$-mixing sequences is automatically $\alpha$-mixing \citep[geometrically, if the rates of the two sequences are also geometric; see Theorem 6.2 in][]{bradley_vol_1}. In terms of generality and robustness of the assumptions, it is therefore much less restrictive to assume that a sequence is geometrically $\alpha$-mixing than to assume that it is geometrically $\beta$ or $\rho$-mixing.

For the sake of completeness, since we have mentioned the class of $\rho$-mixing sequences, let us note that \cite{BenHariz:2005} also obtained results in this context: he showed (see his Corollary 2) that the empirical central limit theorem holds under a condition on the bracketing numbers of  ${\mathcal F}$, and a very weak assumption on the mixing rate.

\section{Main Results}
\label{sec:mains}
Let $(X_k)_{k \in \mathbb{N}}$ be a strictly stationary sequence of random variables with values in a Polish space $\mathcal{X}$ and marginal distribution $P$. Throughout the paper, we work under the assumption that the sequence $(X_k)_{k \in \mathbb{N}}$ is $\alpha$-mixing \citep[also called strongly mixing, introduced by][]{rosenblatt:1956}. Let $(\Omega, \mathcal{F}, \mathbb{P})$ be a probability space and $\mathcal{A}, \mathcal{B}$ two sub-$\sigma$-algebras of $\mathcal{F}$. Recall \citep[e.g.\@ from Chapter 1 in][]{bradley_vol_1} that the $\alpha$-mixing coefficient of $\mathcal{A}$ and $\mathcal{B}$ is defined as
$$
\alpha(\mathcal{A}, \mathcal{B}) = \sup_{A \in \mathcal{A}, B \in \mathcal{B}} \left|\mathbb{P}(A \cap B) - \mathbb{P}(A) \mathbb{P}(B)\right|,
$$
and that the $\alpha$-mixing coefficients of the sequence $(X_k)_{k \in \mathbb{N}}$ are defined as
$$
\alpha(n) = \sup_{j \in \mathbb{N}} \alpha\left(\sigma(X_1, \ldots, X_j), \sigma(X_{j+n}, X_{j+n+1}, \ldots)\right).
$$
The sequence $(X_k)_{k \in \mathbb{N}}$ is said to be $\alpha$-mixing (or strongly mixing) if $\alpha(n) \to 0$ as $n \to \infty$.

For a Borel measurable function $f : \mathcal{X} \to \mathbb{R}$, let $Q_f$ be the càdlàg inverse of the tail function $t \mapsto {\mathbb P}(|f(X_1)|>t)$, i.e.\@
$$
Q_f(u) = \inf\left\{t ~|~ \mathbb{P}(|f(X_1)| > t) \leq u\right\}.
$$
Following \cite{doukhan_massart_rio:1995}, we define the space ${\mathbb L}_{2, \log^2}$ as the space of Borel measurable functions $f : \mathcal{X} \to \mathbb{R}$ for which
$$
  \|f\|^2_{2, \log^2}=  \int_0^1 Q_f^2(u) \{1+(\log u)^2\} ~\mathrm{d}u  < \infty,
$$
modulo the usual equivalence of $P$-almost sure equality. This space is a particular case of the space ${\mathcal L}_{2, \beta}$ defined by \cite{doukhan_massart_rio:1995}, for which the function $\beta^{-1}$ is such that $\beta^{-1}(u)= 1 + (\log u)^2$. The space ${\mathbb L}_{2, \log^2}$ is a normed subspace of ${\mathbb L}_2(P)$. 

If $\mathcal{F}$ is a
subset of $\mathbb{L}_1(P)$, we  define the empirical process $G_n \in \ell^\infty(\mathcal{F})$  of the sequence $(X_k)_{k \in \mathbb{N}}$ by the identity \eqref{def:empirical}.
For $x > 0$ we define the function $L_2(x) = 1 + (\log x)^2$. For an arbitrary norm $\|\cdot\|$ on $\mathcal{F}$, such as $\|\cdot\|_{2,\log^2}$, the entropy $H_{[\,]}(t, \mathcal{F}, \|\cdot\|)$ with respect to $\|\cdot\|$ is defined completely analogously to the entropy with respect to $\|\cdot\|_2$. Finally, if $P$ is a (probability) measure, we may sometimes write $Pf = \int f ~\mathrm{d}P$.

\begin{theorem}
\label{thm:empirical_process_main_result}
    Suppose that the strictly stationary sequence $(X_k)_{k \in \mathbb{N}}$ is strongly mixing with mixing rate $\alpha(n) \lesssim q^n$ for some $0 < q < 1$. If $\mathcal{F} \subseteq \mathbb{L}_{2,\log^2}$ is a function class satisfying the entropy condition
    \begin{equation}\label{EntropyCondition}
    \int_0^1 \sqrt{H_{[\,]}({t, \mathcal F}, \|\cdot\|_{2, \log^2}) L_2 \{H_{[\,]}({t, \mathcal F}, \|\cdot\|_{2, \log^2})\}} ~\mathrm{d}t < \infty,
    \end{equation}
    then the following statements  hold:
    \begin{enumerate}
        \item For any $f,g \in \mathcal{F}$, the expression
        $$
        \Gamma(f,g) = \mathrm{Cov}\left (f(X_1), g(X_1)\right )+ \sum_{i=2}^\infty \mathrm{Cov}\left (f(X_1), g(X_i)\right )+
        \sum_{i=2}^\infty \mathrm{Cov}\left (f(X_i), g(X_1)\right ) \, .
        $$
        is well-defined, with the series on the right-hand side being absolutely convergent.
        \item $G_n \rightsquigarrow G$ in $\ell^\infty(\mathcal{F})$ for a tight mean-zero Gaussian process $G$ with covariance function $\Gamma$.
    \end{enumerate}
\end{theorem}

\begin{remark}\label{rk:norms}
For any norm $\|\cdot\|$ on ${\mathcal F}$ such that 
$\|f\|_{2, \log^2} \leq C \|f\|$, the entropy condition \eqref{EntropyCondition} holds as soon as 
\begin{equation}\label{dominatingnorm}
    \int_0^1 \sqrt{H_{[\,]}({t, \mathcal F}, \|\cdot\|) L_2 \{H_{[\,]}({t, \mathcal F}, \|\cdot\|)\}} ~\mathrm{d}t < \infty \, .
\end{equation}
In particular, the result of Theorem \ref{thm:empirical_process_main_result} holds as soon as \eqref{dominatingnorm} holds for the norm $\|\cdot\|_p$ on ${\mathbb L}_p(P)$ with $p>2$. The case of the norm $\|\cdot\|_\infty$ is interesting because it allows us to deal with compact classes of smooth functions on ${\mathbb R}^d$; in particular, we infer from \eqref{dominatingnorm} that the class $C^{\alpha}([0,1]^d)$ is a Donsker class as soon as $\alpha>d/2$ \citep[with the same notations and arguments as in  Chapter 2.7 of][]{vandervaart_wellner:1996}. Recall that, for the  norm $\|\cdot\|_\infty$, the entropy with bracketing and the usual entropy are equivalent. 
\end{remark}

\smallskip

In the following corollary, we give an entropy condition in terms of the  norm $\|\cdot\|_2$.

\begin{corollary}
\label{cor:empirical_process_corollary}
    Suppose that the strictly stationary sequence $(X_k)_{k \in \mathbb{N}}$ has marginal distribution $P$ and is strongly mixing with mixing rate $\alpha(n) \lesssim q^n$ for some $0 < q < 1$. Let $\mathcal{F} \subseteq \mathbb{L}_{2}(P)$ be a function class with measurable envelope function $F$. Assume that
    $F \in \mathbb{L}_p(P)$ for some $p>2$, and that
$$
 \int_0^1 L_2(t) \sqrt{H_{[\,]}(t, {\mathcal F}, \|\cdot\|_{2})} ~\mathrm{d}t < \infty.
$$
Then the conclusion of Theorem \ref{thm:empirical_process_main_result} holds.
\end{corollary}

\begin{remark}\label{rkbeta}
From \cite{doukhan_massart_rio:1995}, it follows that 
for geometrically $\beta$-mixing sequences, the conclusion of Theorem \ref{thm:empirical_process_main_result} holds provided that
$F \in \mathbb{L}_p(P)$ for some $p>2$, and the condition \eqref{dmrG} is satisfied.
\end{remark}

\begin{remark} \label{rem:BH}
Let  $\|\cdot\|_{1}$ be the norm on ${\mathbb L}_1(P)$.
 For geometrically $\alpha$-mixing sequences,  \cite{BenHariz:2005} proved that 
 the conclusion of Theorem \ref{thm:empirical_process_main_result} holds provided that the envelope function $F$ is bounded and
$$
 \int_0^1 \left ( H_{[\,]}(t, {\mathcal F}, \|\cdot\|_{1}) \right )^2 ~\mathrm{d}t < \infty \, .
$$
Now, if $F$ is bounded by $M$, using that $\|f \|_{2} \leq \sqrt{M} \sqrt{\|f \|_{1}}$, we easily deduce from Corollary 
\ref{cor:empirical_process_corollary} that  the conclusion of Theorem \ref{thm:empirical_process_main_result}  holds as soon as 
\begin{equation}\label{6}
 \int_0^1 L_2(t)\sqrt{ \frac{H_{[\,]}(t, {\mathcal F}, \|\cdot\|_{1})}{t}} ~\mathrm{d}t < \infty \, ,
\end{equation}
which improves on Ben Hariz's result. To see this, use the bound $N_{[\,]}(t,\mathcal{F}, \|\cdot\|_2) \leq N_{[\,]}(t^2 / M,\mathcal{F}, \|\cdot\|_1)$ and the change of variable $u = t^2 / M$. For instance, \eqref{6} holds provided that  $H_{[\,]}(t, {\mathcal F}, \|\cdot\|_{1})\leq C / \{ t (1+|\log t|)^{6+\varepsilon}\}$ for some $C>0, \varepsilon>0$. 
\end{remark}

\smallskip

The following theorem can be used to extend the convergence results from Theorem \ref{thm:empirical_process_main_result} and Corollary \ref{cor:empirical_process_corollary} to the sequential empirical process. This is standard knowledge for i.i.d. random variables; see, for instance, Theorem 2.12.1 in \cite{vandervaart_wellner:1996}. \cite{buecher:2015} proves a special case of this result for the $d$-dimensional uniform empirical process indexed in indicator functions of hyperrectangles $[0,x_1] \times \ldots \times [0,x_d]$, $(x_1, \ldots, x_d) \in [0,1]^d$. This is a uniformly bounded function class, which simplifies some of the technical steps. We extend this result to the general empirical process indexed in possibly unbounded function classes. Our proof technique is however quite similar to those provided by \cite{buecher:2015} or Theorem 2.12.1 in \cite{vandervaart_wellner:1996}.
\begin{theorem}
\label{thm:kiefer_equivalence}
    Let $(X_k)_{k \in \mathbb{N}}$ be a strictly stationary $\alpha$-mixing  process taking values in some Polish space $\mathcal{X}$, with marginal distribution $P$. For $u \in (0,1]$, let $\alpha^{-1}(u)= \sum_{i \geq 0} {\bf 1}_{u \leq \alpha(i)}$. Let $\mathcal{F}$ be a class of Borel measurable functions $f : \mathcal{X} \to \mathbb{R}$ with a Borel measurable envelope function $F : \mathcal{X} \to \mathbb{R}$, and suppose that $\mathcal{F}$ contains a countable subset $\mathcal{F}_0$ that is dense in $\mathcal{F}$ with respect to pointwise convergence. Define the processes $K_n \in \ell^\infty([0,1] \times \mathcal{F})$ by
    $$
    K_n(s,f) = \frac{1}{\sqrt{n}} \sum_{i=1}^{\lfloor ns\rfloor} \{f(X_i) - \mathbb{E}f(X_k)\},
    $$
    and let $G_n$ be the empirical process from Eq.\@ \eqref{def:empirical}.
    Assume that 
\begin{equation} \label{eq:condDMR}
\int_0^{1}  \alpha^{-1} (u) Q^2_F (u) ~\mathrm{d}u < \infty \, .
\end{equation}
Then the following statements are equivalent:
    \begin{enumerate}
        \item\label{it:empirical_process} $G_n \rightsquigarrow G$ in $\ell^\infty(\mathcal{F})$ for some tight mean-zero Gaussian process $G$,
        \item\label{it:kiefer} $K_n \rightsquigarrow K$ in $\ell^\infty([0,1]\times\mathcal{F})$ for some tight mean-zero Gaussian process $K$ with covariance function
        $$
        \mathrm{Cov}\{K(s,f), K(t,g)\} = (s \land t) \mathrm{Cov}\{G(f), G(g)\}.
        $$
    \end{enumerate}
\end{theorem}

Under the conditions of Theorem \ref{thm:empirical_process_main_result} or Corollary \ref{cor:empirical_process_corollary},  condition \eqref{eq:condDMR} is satisfied.  This leads to the following corollary.

\begin{corollary}\label{K-process}
    Assume that the conditions of Theorem \ref{thm:empirical_process_main_result} or Corollary \ref{cor:empirical_process_corollary} are satisfied, and that the function class $\mathcal{F}$ contains a countable subset that is dense with respect to pointwise convergence. Then $K_n \rightsquigarrow K$ in $\ell^\infty([0,1] \times \mathcal{F})$, where $K_n$ and $K$ are as in Theorem \ref{thm:kiefer_equivalence}.
\end{corollary}

\begin{remark} \label{Rq-DMR-Kiefer}
From Theorem \ref{thm:kiefer_equivalence}, we can also deduce the weak convergence of the sequential empirical process $K_n$ for $\beta$-mixing sequences. More precisely,  if the function class $\mathcal{F}$ contains a countable subset that is dense with respect to pointwise convergence, then $K_n \rightsquigarrow K$ in $\ell^\infty([0,1] \times \mathcal{F})$ under the entropy condition (2.10) of \cite{doukhan_massart_rio:1995}. For geometrically $\beta$-mixing sequences, the condition (2.10) of \cite{doukhan_massart_rio:1995} holds provided  that the envelope function $F$
lies in $\mathbb{L}_p(P)$ for some $p>2$, and the condition \eqref{dmrG} is satisfied (see Remark \ref{rkbeta}). For arithmetically $\beta$-mixing sequences, the condition (2.10) of \cite{doukhan_massart_rio:1995} holds if condition (2.15) of the same paper is satisfied. 
\end{remark}

\section[Rosenthal inequality]{Rosenthal inequality and maximal inequalities for geometrically $\alpha$-mixing sequences}

Let ${\mathcal G}$ be any finite set of centered functions of ${\mathbb L}_\infty (P)$. In this section, we give upper bounds for
$$
{\mathbb E} \left (  \max_{g \in {\mathcal G}} |G_n(g)| \right )
$$ that will be used repeatedly in the proof of Theorem \ref{thm:empirical_process_main_result}. These bounds are based on the following Rosenthal inequality, which follows from the Bernstein inequality of \cite{MPR:2009}. This Rosenthal inequality is of interest in its own right.

\begin{proposition} \label{prop:Rosenthalgeo}Let $(Y_i)_{i \in {\mathbb N}}$ be a  strictly stationary sequence of real-valued random variables, bounded by $M$ and centered. Assume that its $\alpha$-mixing coefficients $(\alpha(n))_{n \geq 0}$ satisfy for some $\gamma >0$ and all $n \geq 1$, $\alpha(n) \leq {\rm e}^{-\gamma n}$. Then, for $S_n=Y_1+ \cdots + Y_n$, the following Rosenthal bounds holds: there exists a positive finite  constant $C_\gamma$ depending only on $\gamma$ such that, for any $p\geq 1$ and any positive integer $n$, 
\begin{equation} \label{consequenceBernstein}
 \frac{\|S_n\|_p}{\sqrt n} \leq C_\gamma \left (  \sqrt{p V}+ \frac{pM}{\sqrt n} \left (1 +\left ( \log n \right )^2\right ) \right ) \, ,   
\end{equation}
where $V= {\mathbb E}(Y_1^2) + 2 \sum_{k>0} | {\mathbb E}(Y_1Y_{k+1}) |$.  
\end{proposition}

\begin{proof}[Proof of Proposition \ref{prop:Rosenthalgeo}]
From Inequality (2.3) in  \cite{MPR:2009}, we get that there exists  positive constants $\kappa$ and $c$ only depending only on $\gamma$ such that for any $n \geq 1$ and $p \geq 1$, 
\begin{align*}
\frac{\|S_n\|^p_p}{n^{p/2}} &= p \int_0^{+\infty} x^{p-1} {\mathbb P} \left (  \left | 
\sum_{i=1}^n Y_i \right | \geq x \sqrt{n}\right ) ~\mathrm{d}x \\
&\leq \kappa p  \int_0^{+\infty} x^{p-1} \exp \left (  -\frac{c x^2}{n^{-1} M^2 + V}\right ) ~\mathrm{d}x + \kappa p  \int_0^{+\infty} x^{p-1} \exp \left (  -\frac{c x \sqrt{n}}{ M (\log n)^2 }\right ) ~\mathrm{d}x \, .
\end{align*}
By making the change of variables $u^2= 2 c x^2/\{n^{-1} M^2 + V\}$, we get
\begin{align*}
 p \int_0^{+\infty} x^{p-1} \exp \left (  -\frac{c x^2}{n^{-1} M^2 + V}\right ) ~\mathrm{d}x &= 
   \left ( \frac{n^{-1} M^2 + V} { 2 c }  \right )^{p/2 }p \int_0^{+\infty} u^{p-1} \exp  (  -u^2/2 ) ~\mathrm{d}u \\
   &\leq K  \left ( \frac{n^{-1} M^2 + V} { 2 c }  \right )^{p/2 } p^2 p^{p/2}
\end{align*}
for some universal constant $K$. On the other hand,
\[
p  \int_0^{+\infty} x^{p-1} \exp \left (  -\frac{c x \sqrt{n}}{ M (\log n)^2 }\right ) ~\mathrm{d}x =   \left ( \frac{ M (\log n)^2 }{c  \sqrt{n}}\right )^p p \int_0^{+\infty}u^{p-1}{\rm e}^{-u} ~\mathrm{d}u =  \left ( \frac{ M (\log n)^2 }{c  \sqrt{n}}\right )^p p \Gamma(p) \, .
\]
The inequality \eqref{consequenceBernstein} follows from the previous considerations and the fact that $p\Gamma(p) = \Gamma(p+1) \leq (p/e)^p \sqrt{p}$.
\end{proof}
\medskip

Let $(X_k)_{k \in \mathbb{N}}$ be as in Theorem \ref{thm:empirical_process_main_result}. By Rio's covariance inequality \cite[see Theorem 1.1 in][]{rio:2017}, there exists a positive constant $K_\alpha$ (depending only on $(\alpha(k))_{k \geq 0}$), such that, for any $f \in {\mathbb L}_{2, \log^2}$, 
\begin{equation}\label{Variance}
V(f):= \text{Var}(f(X_1)) + 2 \sum_{k>0} | \text{Cov}(f(X_1)f(X_{k+1})) | \leq K_\alpha \|f\|^2_{2, \log^2} \, .
\end{equation}
Applying Proposition \ref{prop:Rosenthalgeo} and proceeding as in Section 4.1 of \cite{DedeckerLouhichi:2002}, we obtain the following maximal inequalities. 
Let ${\mathcal G}$ be any finite set of centered functions of ${\mathbb L}_\infty (P)$ and $m, \delta$ two positive numbers such that $\|g \|_\infty \leq m$ and $\|g\|_{2, \log^2} \leq \delta $, then, setting $H=\max(1, \log | \mathcal G |)$, 
\begin{equation}\label{1}
{\mathbb E} \left (  \max_{g \in {\mathcal G}} |G_n(g)| \right ) \leq C_\alpha \left (  \delta \sqrt H+ \frac{mH}{\sqrt n} \left (1 + \left (\log n \right )^2 \right ) \right ) \, ,
\end{equation}
where $C_\alpha$ is a positive constant depending only on $(\alpha(k))_{k \geq 0}$.
Let $R=H L_2(H)$.  From \eqref{1}, we infer that 
\begin{align}
{\mathbb E} \left (  \max_{g \in {\mathcal G}} |G_n(g)| \right ) &\leq C_\alpha \left (  \delta \sqrt H+ \frac{mH}{\sqrt n}  L_2\left ( \frac n R \right ) + \frac{mH}{\sqrt n} L_2(R)\right ) \nonumber \\ \label{2}
&\leq C_\alpha \left (  \delta \sqrt R+ \frac{mR}{\sqrt n}  L_2\left ( \frac n R \right )  \right ) \, .
\end{align}

\section{Application to the Weighted Empirical Process}
Suppose for this section that the $X_1, \ldots, X_n$ take their values in the $d$-dimensional unit cube. Of the many possible applications of an invariance principle for unbounded function classes, a particularly interesting one is the weighted empirical process $Z_n$, defined by $Z_n(x) = G_n(\textbf{1}_{[0,x]})/q(x)$. Here $q$ is some non-negative weight function and $G_n$ is the usual empirical process \eqref{def:empirical} indexed in the class of indicator functions $\textbf{1}_{[0,x]}$, $x \in [0,1]^d$, where we use the notation $[0,x] = [0,x_1] \times \ldots \times [0,x_d]$. Convergence of the weighted empirical process has numerous statistical applications, and we will give one example from change point analysis at the end of this section.

Apart from the classical Chibisov-O'Reilly theorems \citep{chibisov:1964,oreilly:1974} and related works, which solve the problem for the weighted one-dimensional uniform empirical process, there is also some literature covering more general cases. For instance, \cite{ruymgaart_wellner:1984} and \cite{einmahl_ruymgaart_wellner:1988} establish convergence of the weighted empirical process indexed in rectangles, while \cite{alexander:1987} considers the weighted empirical process indexed in general sets. These works all consider i.i.d.\@ data. For weakly dependent observations, the literature is very scant. \cite{fears_mehra:1974} prove convergence of the weighted univariate empirical process for stationary $\phi$-mixing sequences, which is generalised by \cite{ahmad_lin:1980} to the non-stationary case. \cite{shao_yu:1996} investigate the weighted univariate empirical process under a moment condition on the increments, covering both strong mixing and $\rho$-mixing. For multivariate data, results are given by \cite{harel:1980} and \cite{harel_puri:1987}, who obtain sequential convergence results for the weighted scale-transformed process $[\sqrt{n}(F_n - F) \circ \phi_n]/q$, where, with $F_{n,j}$ denoting the empirical distribution function of the $j$-th coordinate of the observed data, $\phi_n(t_1, \ldots, t_d) = (F_{n,1}^{-1}(t_1), \ldots, F_{n,d}^{-1}(t_d))$. Their results are valid for row-wise $\phi$-mixing and strongly mixing triangular arrays \citep[strong mixing only in][]{harel_puri:1987}, establish convergence in the Skorohod topology and suppose some further technical assumptions like continuous distributions for $X_1, \ldots, X_n$ and growth rates on the weight function $q$ depending on the dimension $d$. In \cite{harel_puri:1990}, the authors derive similar results for processes indexed in general rectangles.

In the following result, we apply our general invariance principle from Section \ref{sec:mains} to obtain convergence of the weighted multivariate empirical process under a strong mixing assumption. In some respects, our result is more flexible than those by \cite{harel_puri:1987} in that we do not require continuous distributions or dimension-dependent bounds on $q$. To state our result, we require the notion of a completely monotone function, which will be the correct multivariate version of the usual monotonicity assumption on $q$ in the univariate results. If $q : [0,1]^d \to [0,\infty)$ is a function and $B = (a_1,b_1] \times \ldots \times (a_d,b_d]$ a $d$-dimensional hyperrectangle, we can assign $B$ a quasivolume via the formula 
$$
\Delta(q ; B) = \sum_{j_1, \ldots, j_d \in \{0,1\}} (-1)^{j_1 + \ldots + j_d} q\{b_1 + j_1(a_1 - b_1), \ldots, b_d + j_d(a_d - b_d)\}.
$$
This is the exact same way in which one calculates the probability of a hyperrectangle from a given distribution function. If $\Delta(q;B)$ is non-negative for any hyperrectangle $B$, we say that $q$ is completely monotone. The main ingredient in the proof of the following theorem is a multivariate generalisation of the monotone inequality \citep{wellner:1977} to relate the process $Z_n$ to the empirical process indexed in the function class $\textbf{1}_{[0,x]}/q$, $x \in [0,1]^d$, as opposed to $\textbf{1}_{[0,x]}/q(x)$, $x \in [0,1]^d$. In this context, we agree on the notational convention $0/0 := 0$.

\begin{theorem}
\label{thm:weighted}
    Let $(X_k)_{k \in \mathbb{N}}$ be a strictly stationary and strongly mixing sequence in $(0,1]^d$ with mixing rate $\alpha(n) \lesssim r^n$ for some $0 < r < 1$. Suppose that $q : [0,1]^d \to [0,\infty)$ is completely monotone and right-continuous in every argument, $q > 0$ on $(0,1]^d$, and that $q(x_1, \ldots, x_d) = 0$ whenever $x_j = 0$ for some $j = 1,\ldots, d$. Suppose furthermore that $1/q \in {\mathbb L}_p(P)$ for some $p > 2$. Define the sequence of processes $Z_n \in \ell^\infty([0,1]^d)$ by $Z_n(x) = G_n({\bf 1}_{[0,x]})/q(x)$, where $G_n$ is the empirical process indexed in $\mathcal{F} = \{{\bf 1}_{[0,x]} ~|~ x \in [0,1]^d\}$, based on the observations $X_1, \ldots, X_n$. Then $Z_n \rightsquigarrow Z$ in $\ell^\infty([0,1]^d)$ for some tight process $Z \in \ell^\infty([0,1]^d)$. Furthermore, $Z$ is given by the identity $Z(x) = G({\bf 1}_{[0,x]})/q(x)$, where $G \in \ell^\infty(\mathcal{F})$ is a tight mean-zero Gaussian process whose covariance function $\Gamma$ is given by
            $$
        \Gamma(f,g) = \mathrm{Cov}\left (f(X_1), g(X_1)\right )+ \sum_{i=2}^\infty \mathrm{Cov}\left (f(X_1), g(X_i)\right )+
        \sum_{i=2}^\infty \mathrm{Cov}\left (f(X_i), g(X_1)\right ) \, ,
        $$
the series in the expression of $\Gamma(f,g)$ being absolutely convergent. 
\end{theorem}

We can also obtain a sequential version of Theorem \ref{thm:weighted} by noting that the weighted empirical process $Z_n$ can also be understood as the usual empirical process indexed in the class of functions $\textbf{1}_{[0,x]}/q(x)$, $x \in [0,1]^d$. This function class satisfies the conditions of Theorem \ref{thm:kiefer_equivalence}, with the envelope function given by $F = 1/q$. To see that this is indeed an envelope function for this function class, consider that for any fixed $x, y \in [0,1]^d$ it holds that 
$$
\left(\frac{\textbf{1}_{[0,x]}}{q(x)}\right)(y)= \begin{cases}
    1/q(x) &\quad \textrm{if } \forall j = 1, \ldots, d: y_j \leq x_j, \\
    0 &\quad \textrm{otherwise}.
\end{cases}
$$
In the first case, we also have $1/q(x) \leq 1/q(y)$, since $q$ is assumed to be completely monotone, which in particular implies monotonicity in every coordinate. Thus, the left-hand side in the above display is always bounded by $1/q(y)$, which means that $1/q$ is an envelope function of the class $\textbf{1}_{[0,x]}/q(x)$, $x \in [0,1]^d$.
\begin{corollary}
\label{cor:weighted_sequential}
    We use the notation of Theorem \ref{thm:weighted} and assume that the conditions of that theorem are satisfied. Define the processes $K_n$, $n \in \mathbb{N}$, by $K_n(s,x) = \sqrt{\lfloor ns\rfloor/n} \,Z_{\lfloor ns\rfloor}(x)$, i.e.\@ $K_n$ is the sequential version of $Z_n$. Then $K_n \rightsquigarrow K$ in $\ell^\infty\left([0,1]\times [0,1]^d\right)$ for some tight mean-zero Gaussian process $K$ with covariance function
    $$
    \mathrm{Cov}\{K(s,x), K(t,y)\} = (s \land t) \frac{\Gamma\left({\bf 1}_{[0,x]}, {\bf 1}_{[0,y]}\right)}{q(x)q(y)},
    $$
    where $\Gamma$ is the covariance function from the statement of Theorem \ref{thm:weighted}.
\end{corollary}

This sequential limit theorem can be used to derive critical values for change-point tests to detect changes in the joint distribution of a multivariate time series. Empirical processes have been used for change-point detection before, see for instance \cite{inoue2001testing}, but the weighting function $q$ allows for more sensitive detection in the lower tail of the joint distribution. To construct the test, we define the statistics
\begin{equation*}
D_n(k):=\sup_{x\in(0,1)^d}\left|\frac{\sqrt{k}}{\sqrt{n}}Z_k(x)-\frac{k}{n}Z_n(x)\right|
\end{equation*}
for the candidate time points $k=1,...,n-1$ of a change in distribution. These statistics for individual candidate change points can be aggregated in different ways to obtain a test statistic for an unknown change point, e.g.
\begin{equation*}
T_{n,\max}=\max_{k=1,..,n-1}D_n(k) \qquad\text{or} \qquad T_{n,\operatorname{sum}}=\frac{1}{n}\sum_{k=1}^{n-1}D_n(k).
\end{equation*}
By Corollary \ref{cor:weighted_sequential} and the continuous mapping theorem, we can conclude that
\begin{align*}
T_{n,\max} &\rightsquigarrow \sup_{s\in[0,1],x\in[0,1]^d}\left|K(s,x)-sK(1,x)\right|,\\
T_{n,\operatorname{sum}} &\rightsquigarrow \int_0^1\sup_{x\in[0,1]^d}\left|K(s,x)-sK(1,x)\right| ~\mathrm{d}s.
\end{align*}
In practice, obtaining critical values from the limit distribution requires the estimation of the covariance operator $\Gamma$ from Theorem \ref{thm:weighted}. To avoid estimating the covariance operator, one can use the sampling window method, a variant of subsampling adapted to time series: Choose a subsample length $s_L<n$, calculate the $n-s_L+1$ test statistics 
$$
T(X_1,...,X_{s_L}), T(X_2,...,X_{s_L+1}), \ldots, T(X_{n-s_L+1},...,X_{n})
$$
for the desired statistic $T \in \{T_{s_L, \max}, T_{s_L, \mathrm{sum}}\}$
on the subsamples of $s_L$ consecutive observations. As a critical value, use the empirical quantile of the resulting $n-s_L+1$ values. By Corollary 3.2 of  \cite{politis1994large}, this leads to consistent estimation of the quantiles provided that the time series is strongly mixing, $s_L\rightarrow \infty$, and $s_L/n\rightarrow 0$. Moreover, the sampling window procedure is particularly well suited to change-point testing: If there is at most one change-point, most of the subsamples will not contain this change, so the distribution under the null-hypothesis of no change is consistently estimated, 	thereby preserving the power of the test.

\begin{figure}[t]
\centering
\includegraphics[width=0.8\textwidth]{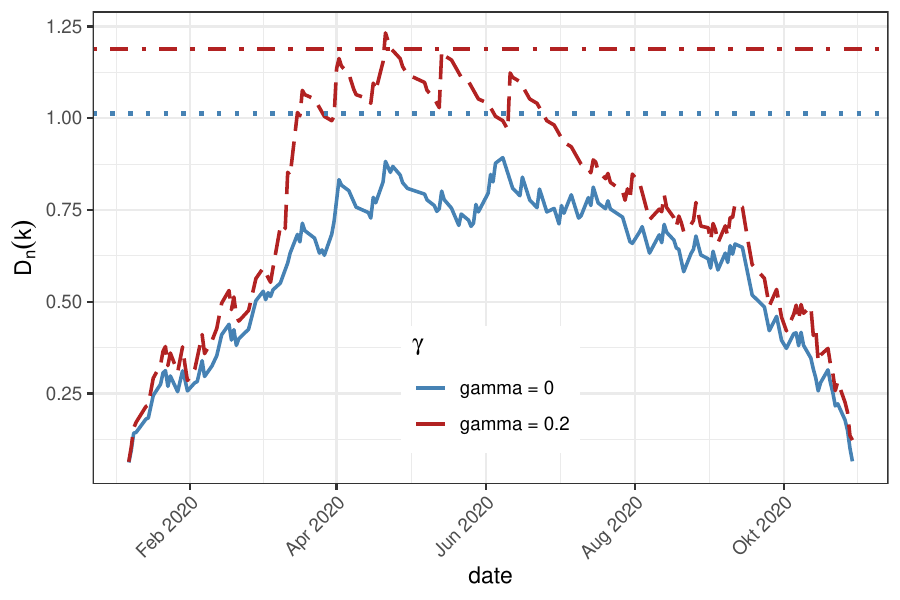}
\caption{Weighted supremum norm $D_n$ of the difference in the bivariate distribution of the log-returns of DAX and Nikkei stock indices, weight function  $q(x_1,x_2)=x_1^{\gamma}x_2^{\gamma}$ with $\gamma=0$ (blue solid line) or $\gamma=0.2$ (red dashed line). The critical values (level $\alpha=0.05$) for the $\max$-type statistic are indicated by the horizontal lines (blue dotted for $\gamma=0$, red dash-dotted for $\gamma=0.2$), so an exceedance indicates a significant result. }\label{fig:change}
\end{figure}

To illustrate this procedure, we investigate a two-dimensional time series consisting of the daily log-returns of the DAX and the Nikkei stock indices from January 1st to October 30th, 2020 ($d=2$ and $n=196$ joint trading days). To obtain a distribution within the unit square, we replace the observations with their normalized ranks (separately for the two indices). We apply the $\max$-type or the $\operatorname{sum}$-type test with weight function $q(x_1,x_2)=x_1^{\gamma}x_2^{\gamma}$, either with $\gamma=0$ (non-weighted) or $\gamma=0.2$ (weighted). We have choosen $s_L=33$ as the length of the subsamples. The test based on $T_{n,\max} $ leads to the p-values $0.097$ (non-weighted) and $0.024$ (weighted). The test based on $T_{n,\operatorname{sum}}$ yields the p-values $0.048$ (non-weighted) and $0.006$ (weighted). As the year 2020 was strongly shaped by the COVID-19 pandemic, a change in the joint distribution seems plausible. The smaller $p$-values of the weighted tests might be a sign that the change affects the lower tail of the joint distribution and is therefore more difficult to detect using the unweighted test. The $\max$-type tests are illustrated in Figure \ref{fig:change}.

\section{Proofs}
\subsection{Proofs of the Main Results}
To prove Theorem \ref{thm:empirical_process_main_result}, we need the following preliminary lemma.

\begin{lemma}\label{lembis}
For any function $h$ in ${\mathbb L}_{2, \log^2}$, we have 
$$
\left \|h {\bf 1}_{|h|>a} \right \|_1 \leq \frac{2 \|h\|^2_{2, \log^2} }{a L_2(a/\|h\|_{2, \log^2})} \, .
$$
\end{lemma}

\begin{proof}[Proof of Lemma \ref{lembis}]
As in \cite{doukhan_massart_rio:1995}, the result is actually  true with 
$\delta(h)$ in place of  $\|h\|_{2, \log^2}$, where
$$
\delta(h)= \sup_{u \in (0,1]} Q_h(u) \sqrt{B(u)} \quad \text{and} \quad B(x)=\int_0^x  L_2(t) ~\mathrm{d}t \, .
$$
The lemma then follows by noticing that, according to (2.8) in \cite{doukhan_massart_rio:1995}, $\delta(h)\leq \|h\|_{2, \log^2}$.

Let us prove 
Lemma \ref{lembis} with $\delta(h)$. Note first that, for $x \in (0, 1]$, 
$$
B(x)=x\left( \left (  \log x \right )^2 +3 +2 \left |  \log x \right | \right) \geq x L_2(x) \, .
$$
From the definition of $\delta(h)$, we infer that, for any $u \in (0,1]$,
$$
Q_h(u) \leq \frac{\delta (h)}{\sqrt{B(u)}} \leq \frac{\delta (h)}{\sqrt{u L_2(u)}} := f(u)
$$
(note that $f$ is decreasing on ${\mathbb R}_+$). Now, 
\begin{equation}\label{3bis}
\left \|h {\bf 1}_{|h|>a} \right \|_1 = \int_0^{Q_h^{-1}(a)} Q_h (u) ~\mathrm{d}u  \leq  \int_0^{f^{-1}(a)} f (u) ~\mathrm{d}u \, .
\end{equation}
Furthermore, for $z \in (0,1]$, 
$$
\int_0^z f(x) ~\mathrm{d}x \leq \frac{\delta(h)}{\sqrt{L_2(z)}} \int_0^z \frac 1 {\sqrt x} ~\mathrm{d}x = 2 z f(z) \, .
$$
It follows from \eqref{3bis} that 
\begin{equation}\label{4bis}
\left \|h {\bf 1}_{|h|>a} \right \|_1 \leq 2 a f^{-1}(a) \, .
\end{equation}
Furthermore, observe that
\begin{equation}
    \label{eq:claim_1}
f^{-1}(a) \leq \left ( \frac{\delta(h)}{a} \right )^2 \frac{1}{L_2(a/\delta(h))} \, .
\end{equation}
To see this, set 
$$
b=\left ( \frac{\delta(h)}{a} \right )^2 \frac{1}{L_2(a/\delta(h))} \, .
$$
Direct computations then lead to 
\[
f(b) = \frac{ a \sqrt{L_2\left ( \frac{a}{\delta(h)} \right )}}{ \sqrt{ L_2\left ( \left (\frac{a}{\delta(h)}\right )^2 L_2\left ( \frac{a}{\delta(h)} \right ) \right ) }} \leq a,
\]
and \eqref{eq:claim_1} follows by recalling that $f$ is decreasing on ${\mathbb R}_+$. The claim of Lemma \ref{lembis} (with $\delta(h)$ in place of  $\|h\|_{2, \log^2}$) now follows from \eqref{4bis} and \eqref{eq:claim_1}.
\end{proof}

\begin{proof}[Proof of Theorem \ref{thm:empirical_process_main_result}]
We begin with an equivalent characterisation of the entropy condition \eqref{EntropyCondition}. Introduce the function
$$
\phi(x)=\sqrt{x}(1+ \log(1+x)) \, .
$$
Then, one can check that $\phi$ is subadditive and that the entropy condition \eqref{EntropyCondition} is equivalent to 
\begin{equation}\label{7}
  \int_0^1 \phi \left (H_{[\,]}({t, \mathcal F}, \|\cdot\|_{2, \log^2}) \right ) ~\mathrm{d}t < \infty \, .
\end{equation}
For technical reasons, the subadditivity of $\phi$ makes this representation more useful in the chaining argument below than the original condition in terms of the function $x \mapsto \sqrt{x L_2(x)}$, which is not subadditive.

Let $\sigma$ be a positive number and let ${\mathcal F}_\sigma$ be a class of functions satisfying the condition $\|
f \|_{2, \log^2} \leq \sigma$ for any $f \in {\mathcal F}_\sigma$. Similarly to \cite{doukhan_massart_rio:1995}, we define 
$$
\varphi (\sigma)= \int_0^\sigma \phi  \left (H_{[\,]}({t, \mathcal F}_\sigma, \|\cdot\|_{2, \log^2})\right ) ~\mathrm{d}t \, .
$$

As explained on page 410 of \cite{doukhan_massart_rio:1995}, the asymptotic stochastic equicontinuity of the process $G_n$ of Theorem \ref{thm:empirical_process_main_result} will follow if one can prove that: for any class of functions ${\mathcal F}_\sigma$ satisfying the entropy condition \eqref{7},  it holds  
\begin{equation}\label{mainpoint}
\limsup_{n \rightarrow \infty} {\mathbb E}^* \left ( \sup_{f \in {\mathcal F}_\sigma} \left | G_n(f)\right | \right )  \leq C \varphi(\sigma) \, 
\end{equation}
for some positive constant $C$ that does not depend on ${\mathcal F}_\sigma$. 

Since the finite dimensional convergence of $G_n$ as well as the absolute convergence of the series $\Gamma(f,g)$ can be proved exactly as in \cite{doukhan_massart_rio:1995}, it remains to prove \eqref{mainpoint}. 

\medskip

Denote by $F$ the envelope function of the class ${\mathcal F}_\sigma$. In order to prove \eqref{mainpoint}, we first define ${\mathcal F}_{\sigma, M}=\{f {\bf 1}_{F \leq M} : f \in {\mathcal F}_\sigma \}$, and note that
\begin{equation}\label{firststep}
{\mathbb E}^* \left ( \sup_{f \in {\mathcal F}_\sigma} \left | G_n(f)\right | \right )  \leq {\mathbb E}^* \left ( \sup_{f \in {\mathcal F}_{\sigma, M}} \left | G_n(f)\right | \right ) +2 \sqrt n \|F{\bf 1}_{F>M}\|_1 \, .
\end{equation}

To control the first term on right-hand side in \eqref{firststep}, we use the same chaining method as in \cite{doukhan_massart_rio:1995}. The idea of such a chaining goes back to  \cite{ossiander:1987}. For the sake of completeness, let us recall this decomposition. 

Recall that ${\mathcal F}_{\sigma}$ satisfies the entropy condition \eqref{7}, and  that $\|f\|_{2, \log^2} \leq \sigma$ and $|f|\leq M$ for any $f \in {\mathcal F}_{\sigma, M}$. From now, let $H(x)=H_{[\,]}({x, \mathcal F}_{\sigma}, \|\cdot\|_{2, \log^2})$, and note that
$H_{[\,]}({x, \mathcal F}_{\sigma, M}, \|\cdot\|_{2, \log^2})\leq H(x)$.

Let $\delta_0= \sigma$, and for any integer $k$, $\delta_k=2^{-k}\delta_0$. For each nonnegative integer $k$, we choose a covering of ${\mathcal F}_{\sigma, M}$ by brackets $B_{j,k}=[g_{j,k}, h_{j,k}]$, $1\leq j \leq J_k$, with $\|h_{j,k}-g_{j,k}\|_{2, \log^2} \leq \delta_k$, $|h_{j,k}-g_{j,k}|\leq 2M$, and $J_k \leq \exp(H(\delta_k))$. In each bracket $B_{j,k}$ we choose a function $f_{j,k}$ belonging to ${\mathcal F}_{\sigma, M}$. We now define a mapping $\psi_k$ from ${\mathcal F}_{\sigma, M}$ to $[1, J_k]$ by $\psi_k f =\min \{j \in [1, J_k] : f \in B_{j,k}\}$. Finally we set $\Pi_k f= f_{\psi_k f, k}$ and $\Delta_k f= h_{\psi_k f, k}- g_{\psi_k f, k}$.  From these definitions, we get (see (4.3) and (4.4) in \cite{doukhan_massart_rio:1995}):
\begin{equation}\label{DeltaMaj}
|f-\Pi_k f| \leq \Delta_k f \, , 
\end{equation}
with
\begin{equation}\label{MajDelta}
\|\Delta_k f \|_{2, \log^2} \leq \delta_k \, .
\end{equation}
As in \cite{doukhan_massart_rio:1995}), for any $\delta>0$ we define ${\mathbb H}(\delta)= \sum_{\delta_k \geq \delta} H(\delta_k)$. Note that the mapping $(\psi_0, \ldots, \psi_k)$ ranges in a finite set with cardinality at most $\exp({\mathbb H}(\delta_k))$.

Let us now recall the main decomposition in 
\cite{doukhan_massart_rio:1995} (see (4.8) there). Let $b_k$ be a non-increasing sequence and 
$$
\nu(f)=\min \left \{ k \geq 0 : \Delta_k f > b_k\right \} \, , 
$$
and let $I$ be the identity operator. Then 
\begin{multline*}
I= \Pi_0 +(I-\Pi_0){\bf 1}_{\nu=0} + \sum_{k=1}^\infty (I-\Pi_{k-1}){\bf 1}_{\nu=k, \Delta_k >b_{k-1}}  \\ + 
\sum_{k=1}^\infty (I-\Pi_{k}){\bf 1}_{\nu=k, \Delta_k \leq b_{k-1}} + \sum_{k=1}^\infty (\Pi_{k}-\Pi_{k-1}){\bf 1}_{\nu \geq k, \Delta_k \leq b_{k-1}} \, .
\end{multline*}
From this decomposition, we infer that 
$$
{\mathbb E}^* \left ( \sup_{ f \in {\mathcal F}_{\sigma, M} } |G_n(f)|\right ) \leq 
{\mathbb E}_1 + {\mathbb E}_2 + {\mathbb E}_3 + {\mathbb E}_4 + {\mathbb E}_5 \, ,
$$
where 
\begin{align*}
{\mathbb E}_1 &= {\mathbb E}^* \left ( \sup_{ f \in {\mathcal F}_{\sigma, M} } |G_n(\Pi_0f)|\right ), \\
{\mathbb E}_2 &= {\mathbb E}^* \left ( \sup_{ f \in {\mathcal F}_{\sigma, M} } \left |G_n((f-\Pi_0f){\bf 1}_{\nu(f)=0}) \right |\right ) \, , \\
{\mathbb E}_3 &= \sum_{k=1}^\infty {\mathbb E}^* \left ( \sup_{ f \in {\mathcal F}_{\sigma, M} } \left |G_n((f-\Pi_{k-1}f){\bf 1}_{\nu(f)=k, \Delta_k f >  b_{k-1}}) \right | \right ) \, ,
\\
{\mathbb E}_4 &= \sum_{k=1}^\infty {\mathbb E}^* \left ( \sup_{ f \in {\mathcal F}_{\sigma, M} } \left |G_n((f-\Pi_{k}f){\bf 1}_{\nu(f)=k, \Delta_k f \leq  b_{k-1}}) \right | \right ) \, ,
\\
{\mathbb E}_5 &= \sum_{k=1}^\infty {\mathbb E}^* \left ( \sup_{ f \in {\mathcal F}_{\sigma, M} } \left |G_n((\Pi_k f -\Pi_{k-1}f){\bf 1}_{\nu(f)\geq k, \Delta_k f \leq  b_{k-1}}) \right | \right ) \, .
\end{align*}

\noindent
{\em Control of ${\mathbb E}_1$.} Applying \eqref{1}, there exists $K>0$ such that
$$
{\mathbb E}_1 \leq K \left ( \sigma \sqrt{H(\sigma)} + \frac{M H(\sigma)}{\sqrt n} \left (1 + (\log n )^2 \right ) \right ) \, .
$$

\medskip

To deal with the terms ${\mathbb E}_i$ for $i=2,3, 4$, we need to specify the sequence 
$b_k$. We choose 
\begin{equation}\label{defbk}
b_k= \frac{\delta_k \sqrt n}{ \left(4+L_2\left ( \frac{n}{{\mathbb H}(\delta_{k+1}) L_2({\mathbb H}(\delta_{k+1}))} \right )\right)\sqrt {{\mathbb H}(\delta_{k+1}) L_2({\mathbb H}(\delta_{k+1}))}} \, .
\end{equation}
Note that, since $x \mapsto \sqrt{x}/(4+L_2(x))$ is non-decreasing, the sequence $(b_k)_{k \geq 0}$ is non-increasing (since $(\delta_k)_{k \geq 0}$ is decreasing).
For this choice of $b_k$, we have the following lemma.
\begin{lemma}\label{mainLemma}
There exists $C>0$ such that
\begin{equation*}
\sup_{f \in {\mathcal F}_{\sigma, M}} \sqrt n  \left \| \Delta_k f {\mathbf 1}_{\Delta_k f >b_k} \right \|_1  \leq C \delta_{k} \phi \left( {\mathbb H}(\delta_{k+1}) \right ).
\end{equation*}
\end{lemma}
\noindent 
We now give the (brief) proof of Lemma \ref{mainLemma}, and then we continue the proof of Theorem \ref{thm:empirical_process_main_result} by examining the terms ${\mathbb E}_i$ for $i=2,3, 4,5$.

\medskip

\noindent
{\em Proof of Lemma \ref{mainLemma}.}
Since $ \|
\Delta_k f \|^2_{2, \log^2} \leq \delta_k$, Lemma \ref{lembis} (with $b_k$ defined in \eqref{defbk}) yields 
\begin{align*}
\sup_{f \in {\mathcal F}_{\sigma, M}} \sqrt n  \left \| \Delta_k f {\mathbf 1}_{\Delta_k f >b_k} \right \|_1 & \leq 
\frac{2\delta_k \left(4+L_2\left ( \frac{n}{{\mathbb H}(\delta_{k+1}) L_2({\mathbb H}(\delta_{k+1}))} \right )\right) \sqrt {{\mathbb H}(\delta_{k+1}) L_2({\mathbb H}(\delta_{k+1}))}}
{L_2\left ( \frac{ \sqrt n}{ \left(4+L_2\left ( \frac{n}{{\mathbb H}(\delta_{k+1}) L_2({\mathbb H}(\delta_{k+1}))} \right )\right)\sqrt {{\mathbb H}(\delta_{k+1}) L_2({\mathbb H}(\delta_{k+1}))}}  \right ) }\\
& \leq C \delta_k \sqrt{{\mathbb H}(\delta_{k+1}) L_2({\mathbb H}(\delta_{k+1}))} \leq C \delta_{k} \phi \left( {\mathbb H}(\delta_{k+1}) \right ), 
\end{align*}
and Lemma \ref{mainLemma} is proved.

\medskip

\noindent
{\em Control of ${\mathbb E}_2$.} Note first that $|g|\leq h$ implies 
\begin{equation}\label{clear}
|G_n(g)|\leq |G_n(h)| +2\sqrt{n}\|h \|_1 \, .
\end{equation}
This follows from the monotonicity of the integral. For instance, we have
$$
G_n(g) = \sqrt{n}\{P_n(g) - P(g)\} \leq G_n(h) + \sqrt{n}\{P(h) - P(g)\} \leq G_n(h) + 2\sqrt{n}\|h\|_1,
$$
and in a similar way one can establish the lower bound $G_n(g) \geq -G_n(h) - 2\sqrt{n}\|h\|_1$. Since $\{ \nu(f)=0\}=\{ \Delta_0 f > b_0\}$, we infer from  \eqref{DeltaMaj} and \eqref{clear} that
$$
{\mathbb E}_2 \leq {\mathbb E}^* \left ( \sup_{f \in {\mathcal F}_{\sigma, M}} 
\left | G_n \left(  \Delta_0 f {\bf 1}_{\Delta_0 f > b_0}\right ) \right |\right ) + 2\sqrt n \sup_{f \in {\mathcal F}_{\sigma, M}} \left \| \Delta_0 f {\mathbf 1}_{\Delta_0 f >b_0} \right \|_1 \, .
$$
Let us recall Claim 1 of \cite{doukhan_massart_rio:1995} (applied to the norm $\|\cdot \|_{2, \log^2}$): there exists $\kappa >0$ such that, for any $f\in {\mathbb L}_{2, \log^2}$, 
\begin{equation}\label{Claim1DMR}
\|f-Pf\|_{2,{\log}^2}\leq \kappa \|f\|_{2,\log^2} \, .
\end{equation}
By \eqref{Claim1DMR} and inequality \eqref{MajDelta} (recall that $\delta_0=\sigma$), for any $f \in {\mathcal F}_{\sigma, M}$,
$$
\left \| \Delta_0 f {\bf 1}_{\Delta_0 f > b_0} - {\mathbb E}\left ( \Delta_0 f {\bf 1}_{\Delta_0 f > b_0}\right ) \right \|_{2, \log^2} \leq \kappa \sigma \, .
$$
Applying \eqref{1} with $\delta=\kappa \sigma$ and $m=2M$, there exists $K>0$ such that
$$
{\mathbb E}^* \left ( \sup_{f \in {\mathcal F}_{\sigma, M}} 
\left | G_n \left(  \Delta_0 f {\bf 1}_{\Delta_0 f > b_0}\right ) \right |\right ) \leq K \left ( \sigma \sqrt{H(\sigma)} + \frac{M H(\sigma)}{\sqrt n} \left (1 + (\log n )^2 \right ) \right ) \, .
$$
Consequently, applying Lemma \ref{mainLemma}, there exists $K>0$ such that
$$
{\mathbb E}_2 \leq K \left ( \sigma \sqrt{H(\sigma)} + \frac{M H(\sigma)}{\sqrt n} \left (1 + (\log n )^2 \right )+ \sigma \phi({\mathbb H}(\delta_{1}))\right ),
$$
where we have used that $\delta_0 = \sigma$.

\medskip

\noindent
{\em Control of ${\mathbb E}_3$.} By \eqref{DeltaMaj} and \eqref{clear}, we have 
\begin{equation}
    \label{eq:E3_bound}
{\mathbb E}_3 \leq \sum_{k=1}^\infty {\mathbb E}^* \left ( \sup_{f \in {\mathcal F}_{\sigma, M}} 
\left | G_n \left(  \Delta_{k-1} f {\bf 1}_{\nu(f)=k,\Delta_k f > b_{k-1}}\right ) \right |\right ) + 2\sqrt n \sum_{k=1}^\infty \sup_{f \in {\mathcal F}_{\sigma, M}} \left \| \Delta_{k-1} f {\bf 1}_{\nu(f)=k,\Delta_k f > b_{k-1}} \right \|_1  .
\end{equation}
By \eqref{Claim1DMR} and inequality \eqref{MajDelta}, for any $f \in {\mathcal F}_{\sigma, M}$,
\begin{equation}
    \label{eq:delta_case_E3}
\left \| \Delta_{k-1} f {\bf 1}_{\nu(f)=k,\Delta_k f > b_{k-1}} - {\mathbb E}\left ( \Delta_{k-1} f {\bf 1}_{\nu(f)=k,\Delta_k f > b_{k-1}}\right ) \right \|_{2, \log^2} \leq \kappa \delta_{k-1} \, .
\end{equation}
Note also that $\nu(f)=k$ implies $\Delta_{k-1} f \leq b_{k-1}$. Hence, applying \eqref{2} with $m=2b_{k-1}$ and $\delta=\kappa \delta_{k-1}$, there exists $C>0$ such that
\begin{multline*}
{\mathbb E}^* \left ( \sup_{f \in {\mathcal F}_{\sigma, M}} 
\left | G_n \left(  \Delta_{k-1} f {\bf 1}_{\nu(f)=k,\Delta_k f > b_{k-1}}\right )
\right |\right ) \leq \\
C \delta_{k-1} \sqrt{{\mathbb H}(\delta_{k}) L_2({\mathbb H}(\delta_{k}))} +\frac{C \delta_{k-1} {\mathbb H}(\delta_{k}) L_2({\mathbb H}(\delta_{k}))}{\left(4+L_2\left ( \frac{n}{{\mathbb H}(\delta_{k}) L_2({\mathbb H}(\delta_{k}))} \right )\right) \sqrt {{\mathbb H}(\delta_{k}) L_2({\mathbb H}(\delta_{k}))}}
 L_2 \left (  \frac{n}{{\mathbb H}(\delta_{k}) L_2({\mathbb H}(\delta_{k}))}\right ) \, ,
\end{multline*}
which implies that
\begin{equation}\label{term1}
 {\mathbb E}^* \left ( \sup_{f \in {\mathcal F}_{\sigma, M}} 
\left | G_n \left(  \Delta_{k-1} f {\bf 1}_{\nu(f)=k,\Delta_k f > b_{k-1}}\right )
\right |\right ) \leq 
 C \delta_{k-1} \sqrt{{\mathbb H}(\delta_{k}) L_2({\mathbb H}(\delta_{k}))} \leq C \delta_{k-1} \phi \left( {\mathbb H}(\delta_{k}) \right ) \, .
 \end{equation}
 On the other hand, since 
 $$
 \{\nu(f)=k,\Delta_k f > b_{k-1}\} \subset \{\Delta_{k-1} f \leq b_{k-1}< \Delta_k f \}
 $$ and since $b_k$ is non-increasing, we get 
 \begin{equation}\label{term2}
 \sup_{f \in {\mathcal F}_{\sigma, M}} \sqrt n \left \| \Delta_{k-1} f {\bf 1}_{\nu(f)=k,\Delta_k f > b_{k-1}} \right \|_1 \leq \sup_{f \in {\mathcal F}_{\sigma, M}} \sqrt n \left \| \Delta_{k} f {\bf 1}_{\Delta_k f > b_{k}} \right \|_1  
 \leq C \delta_{k} \phi \left( {\mathbb H}(\delta_{k+1}) \right ) \, ,
 \end{equation}
 where the last inequality follows from Lemma 
 \ref{mainLemma}. From \eqref{eq:E3_bound}, \eqref{term1} and \eqref{term2}, we finally get 
 $$
 {\mathbb E}_3 \leq C \sum_{k=1}^\infty \left (\delta_{k-1} \phi \left( {\mathbb H}(\delta_{k}) \right ) + \delta_{k} \phi \left( {\mathbb H}(\delta_{k+1}) \right ) \right ) \, .
 $$
 {\em Control of ${\mathbb E}_4$.} By \eqref{DeltaMaj} and \eqref{clear}, we have 
$$
{\mathbb E}_4 \leq \sum_{k=1}^\infty {\mathbb E}^* \left ( \sup_{f \in {\mathcal F}_{\sigma, M}} 
\left |G_n \left(  \Delta_{k} f {\bf 1}_{\nu(f)=k,\Delta_k f \leq b_{k-1}}\right ) \right |\right ) + 2\sqrt n \sum_{k=1}^\infty \sup_{f \in {\mathcal F}_{\sigma, M}} \left \| \Delta_{k} f {\bf 1}_{\nu(f)=k,\Delta_k f \leq  b_{k-1}} \right \|_1 \, .
$$
By \eqref{Claim1DMR} and inequality \eqref{MajDelta}, for any $f \in {\mathcal F}_{\sigma, M}$,
\begin{equation}
    \label{eq:delta_case_E4}
\left \| \Delta_{k} f {\bf 1}_{\nu(f)=k,\Delta_k f \leq b_{k-1}} - {\mathbb E}\left ( \Delta_{k} f {\bf 1}_{\nu(f)=k,\Delta_k f \leq  b_{k-1}}\right ) \right \|_{2, \log^2} \leq \kappa \delta_{k} \, .
\end{equation}
Hence, applying \eqref{2} with $m=2b_{k-1}$ and $\delta=\kappa \delta_{k}$, there exists $C>0$ such that
\begin{multline*}
{\mathbb E}^* \left ( \sup_{f \in {\mathcal F}_{\sigma, M}} 
\left |G_n \left(  \Delta_{k} f {\bf 1}_{\nu(f)=k,\Delta_k f \leq b_{k-1}}\right )
\right |\right ) \leq \\
C \delta_{k} \sqrt{{\mathbb H}(\delta_{k}) L_2({\mathbb H}(\delta_{k}))} +\frac{C \delta_{k-1} {\mathbb H}(\delta_{k}) L_2({\mathbb H}(\delta_{k}))}{\left(4+L_2\left ( \frac{n}{{\mathbb H}(\delta_{k}) L_2({\mathbb H}(\delta_{k}))} \right )\right) \sqrt {{\mathbb H}(\delta_{k}) L_2({\mathbb H}(\delta_{k}))}}
 L_2 \left (  \frac{n}{{\mathbb H}(\delta_{k}) L_2({\mathbb H}(\delta_{k}))}\right ) \, ,
\end{multline*}
which implies that (since $\delta_{k-1}=2\delta_k$),
\begin{equation}\label{term1bis}
 {\mathbb E}^* \left ( \sup_{f \in {\mathcal F}_{\sigma, M}} 
\left |G_n \left(  \Delta_{k} f {\bf 1}_{\nu(f)=k,\Delta_k f \leq b_{k-1}}\right )
\right |\right ) \leq 
 C \delta_{k} \sqrt{{\mathbb H}(\delta_{k}) L_2({\mathbb H}(\delta_{k}))} \leq C \delta_{k} \phi \left( {\mathbb H}(\delta_{k}) \right ) \, .
 \end{equation}
On the other hand, since 
 $$
 \{\nu(f)=k,\Delta_k f \leq b_{k-1}\} \subset \{ b_{k}< \Delta_k f \} \, ,
 $$ we get 
 \begin{equation}\label{term2bis}
 \sup_{f \in {\mathcal F}_{\sigma, M}} \sqrt n \left \| \Delta_{k} f {\bf 1}_{\nu(f)=k,\Delta_k f \leq b_{k-1}} \right \|_1 \leq \sup_{f \in {\mathcal F}_{\sigma, M}} \sqrt n \left \| \Delta_{k} f {\bf 1}_{\Delta_k f > b_{k}} \right \|_1  
 \leq C \delta_{k} \phi \left( {\mathbb H}(\delta_{k+1}) \right ) \, ,
 \end{equation}
 where the last inequality follows from Lemma 
 \ref{mainLemma}. From \eqref{term1bis} and \eqref{term2bis}, we finally get 
 $$
 {\mathbb E}_4 \leq C \sum_{k=1}^\infty \left (\delta_{k} \phi \left( {\mathbb H}(\delta_{k}) \right ) + \delta_{k} \phi \left( {\mathbb H}(\delta_{k+1}) \right ) \right ) \, .
 $$
 {\em Control of ${\mathbb E}_5$.} Since 
 $
 \left | \Pi_k f -\Pi_{k-1}f \right | \leq \Delta_k f + \Delta_{k-1} f
 $ and since $\delta_{k-1} = 2 \delta_k$, we can proceed as for ${\mathbb E}_3$ and ${\mathbb E}_4$: we conclude that there exists $\kappa>0$ such that
 $$
 \left \|(\Pi_k f -\Pi_{k-1}f){\bf 1}_{\nu(f)\geq k, \Delta_k f \leq  b_{k-1}} - {\mathbb E} \left ((\Pi_k f -\Pi_{k-1}f){\bf 1}_{\nu(f)\geq k, \Delta_k f \leq  b_{k-1}} \right )
 \right \|_{2, \log^2} \leq \kappa \delta_k \, .
 $$
 Now, since $\nu(f) \geq k$ implies that $\Delta_{k-1} f \leq b_{k-1}$, we can apply
\eqref{2} with $m=4b_{k-1}$ and $\delta=\kappa \delta_{k}$. We then get the same upper bound as in \eqref{term1bis}: there exists $C>0$ such that 
$$
{\mathbb E}^* \left ( \sup_{ f \in {\mathcal F}_{\sigma, M} } \left |G_n((\Pi_k f -\Pi_{k-1}f){\bf 1}_{\nu(f)\geq k, \Delta_k f \leq  b_{k-1}}) \right | \right ) \leq C \delta_{k} \phi \left( {\mathbb H}(\delta_{k}) \right ) \, ,
$$
and consequently
$$
 {\mathbb E}_5 \leq C \sum_{k=1}^\infty \delta_{k} \phi \left( {\mathbb H}(\delta_{k}) \right ) \, .
 $$
 
\noindent {\em End of the proof of \eqref{mainpoint}.} Collecting the above bounds, there exists $C>0$ such that 
\begin{equation}\label{gather}
{\mathbb E}^* \left ( \sup_{ f \in {\mathcal F}_{\sigma, M} } |G_n(f)|\right ) \leq 
C \left ( 
\sigma \sqrt{H(\sigma)} + \frac{M H(\sigma)}{\sqrt n} \left (1 + (\log n )^2  \right )+
\sum_{k=0}^\infty \delta_{k} \phi \left( {\mathbb H}(\delta_{k}) \right )  
\right ) \, .
\end{equation}
To control the last term on right-hand side, we use the subadditivity of $\phi$. It follows that 
\begin{equation}\label{sub}
\sum_{k=0}^\infty \delta_{k} \phi \left( {\mathbb H}(\delta_{k})\right ) \leq 
\sum_{k=0}^\infty \delta_{k} \sum_{j =0}^k \phi (H(\delta_j)) \leq 
\sum_{j \geq 0} \phi (H(\delta_j)) \sum_{k \geq j} \delta_k \leq 2 \sum_{j \geq 0} \delta_j \phi (H(\delta_j)) \leq 4 \varphi(\sigma) \, .
\end{equation}
Combining \eqref{firststep}, \eqref{gather} and \eqref{sub}, we get that, for any $M>0$,
$$
{\mathbb E}^* \left ( \sup_{ f \in {\mathcal F}_{\sigma} } |G_n(f)|\right ) \leq 
C \left ( 
 \varphi(\sigma) + \frac{M H(\sigma)}{\sqrt n} \left (1 + (\log n )^2  \right )
\right )
+2 \sqrt n \|F{\bf 1}_{F>M}\|_1 \, .
$$
Let $\rho(\sigma)=\varphi(\sigma)/H(\sigma)$, and choose $M = \rho(\sigma) \sqrt{n} (\log n)^{-2}$. Then, for some $C'>0$, 
$$
\mathbb{E}^*\left ( \sup_{ f \in {\mathcal F}_{\sigma} } |G_n(f)|\right ) \leq C'\varphi(\sigma) + 2\sqrt{n} \left \|F {\bf 1}_{F>\rho(\sigma) \sqrt n \left( \log n\right)^{-2}} \right \|_1.
$$
Hence, to prove \eqref{mainpoint}, it suffices to prove that
\begin{equation}
\label{11bis}
\lim_{n \rightarrow \infty} \sqrt{n} \left \|F {\bf 1}_{F>\rho(\sigma) \sqrt n \left( \log n\right)^{-2}} \right \|_1=0\, .
\end{equation}
Recall that the envelope function $F$ belongs to ${\mathbb L}_{2, \log^2}$. Clearly \eqref{11bis} will be true if we can prove that, for any $h \in {\mathbb L}_{2, \log^2}$,
\begin{equation}\label{12bis}
\lim_{n \rightarrow \infty} \sqrt{n} \left \|h {\bf 1}_{|h|> \sqrt n \left( \log n\right)^{-2}} \right \|_1=0\, .
\end{equation}
Now 
\begin{align*}
\sqrt{n} \left \|h {\bf 1}_{|h|> \sqrt n \left( \log n\right)^{-2}} \right \|_1 &= \sqrt n \int_0^1 Q_h(u) {\mathbf 1}_{Q_h(u)> \sqrt n \left( \log n\right)^{-2}} ~\mathrm{d}u  \\
&\leq \int_0^1 \left( \log n \right ) ^2 Q^2_h(u) {\mathbf 1}_{Q_h(u)> \sqrt n \left( \log n\right)^{-2}} ~\mathrm{d}u  \, .
\end{align*}
Since $Q_h$ is non-increasing and square integrable, we infer that $Q_h(u) \leq C u^{-1/2}$ for some $C>0$. Hence if $Q_h(u)> \sqrt n \left( \log n\right)^{-2}$ then $\sqrt n \left( \log n\right)^{-2} <  C u^{-1/2}$. We then easily deduce that, if $\delta \in (0, 1/2)$, then $n^{\delta} \leq K u^{-1/2}$ for some $K>0$. It follows that $\left( \log n\right)^{2} \leq B \left( \log u \right)^{2}$ for some $B>0$. From these considerations, we infer that 
$$
\sqrt{n} \left \|h {\bf 1}_{|h|> \sqrt n \left( \log n\right)^{-2}} \right \|_1 \leq B \int_0^1 \left( \log u \right ) ^2 Q^2_h(u) {\mathbf 1}_{Q_h(u)> \sqrt n \left( \log n\right)^{-2}} ~\mathrm{d}u  \, .
$$
Since $h \in {\mathbb L}_{2, \log^2}$, it follows from the dominated convergence theorem that 
$$
\limsup_{n \rightarrow \infty} \sqrt{n} \left \|h {\bf 1}_{|h|> \sqrt n \left( \log n\right)^{-2}} \right \|_1 \leq \limsup_{n \rightarrow \infty} B \int_0^1 \left( \log u \right ) ^2 Q^2_h(u) {\mathbf 1}_{Q_h(u)> \sqrt n \left( \log n\right)^{-2}} ~\mathrm{d}u  =0 \, ,
$$
and \eqref{12bis} is proved. This completes the proof of \eqref{mainpoint} and of Theorem \ref{thm:empirical_process_main_result}.
\end{proof}
 
\begin{proof}[Proof of Corollary \ref{cor:empirical_process_corollary}]
We use the arguments from Section C (pages 425–426) of \cite{doukhan_massart_rio:1995} with 
$Q_F(u)=u^{-1/p}$ and 
$
\beta^{-1}(u)= L_2(u)
$.
For $x>0$, let $\psi(x)=\sqrt{x L_2(x)}$ and let 
$$
R(x)= \sqrt{\int_0^x L_2(u)u^{-2/p} ~\mathrm{d}u} \, .
$$
Arguing as for (6.6) in \cite{doukhan_massart_rio:1995}, we see that condition \eqref{EntropyCondition} of Theorem \ref{thm:empirical_process_main_result} is satisfied provided
\begin{equation}\label{entrop1}
\int_0^1 \psi \left( H_{[\,]}\left (u^{(p-2)/2p}, {\mathcal F}, \|\cdot\|_{2} \right )\right ) R'(u) ~\mathrm{d}u  < \infty \, .
\end{equation}
Now, for any $u \in (0,1]$ (with $c_p=p/(p-2)$),
$$
R'(u)= \frac{L_2(u)u^{-2/p}}{2 R(u)} \leq \frac{L_2(u)u^{-2/p}}{2 \sqrt{c_pL_2(u)u^{(p-2)/p}}} \leq \frac{\sqrt{L_2(u)}}{2 \sqrt{c_p} u^{(p+2)/2p}} \, .
$$
Consequently, \eqref{entrop1} holds as soon as
$$
\int_0^1 \sqrt{L_2(u)} \psi \left( H_{[\,]}\left (u^{(p-2)/2p}, {\mathcal F}, \|\cdot\|_{2} \right )\right ) u^{-(p+2)/2p} ~\mathrm{d}u  < \infty \, .
$$
Making the change of variables $z=u^{(p-2)/2p}$, this last integral is finite as soon as 
\begin{equation}\label{entrop2}
\int_0^1 \sqrt{L_2(z)} \psi \left( H_{[\,]}\left (z, {\mathcal F}, \|\cdot\|_{2} \right )\right )  ~\mathrm{d}z  < \infty \, .
\end{equation}
Now if \eqref{entrop2} holds, then necessarily (since $z\mapsto H_{[\,]}(z, {\mathcal F}, \|\cdot\|_{2}  )$ is non-increasing) $ H_{[\,]}(z, {\mathcal F}, \|\cdot\|_{2}  )=O(z^{-2})$, and 
$\psi \left( H_{[\,]} (z, {\mathcal F}, \|\cdot\|_{2}) \right ) =O\left(\sqrt{L_2(z) H_{[\,]} (z, {\mathcal F}, \|\cdot\|_{2})}\right )$. Consequently, \eqref{entrop2} holds as soon as 
$$
\int_0^1 L_2(z)\sqrt{ H_{[\,]} (z, {\mathcal F}, \|\cdot\|_{2})} ~\mathrm{d}z  < \infty \, ,
$$
and Corollary \ref{cor:empirical_process_corollary} is proved.
\end{proof}
 
\begin{proof}[Proof of Theorem \ref{thm:kiefer_equivalence}]
    The implication from \ref{it:kiefer} to \ref{it:empirical_process} follows from the continuous mapping theorem \citep[Theorem 1.3.6 in][]{vandervaart_wellner:1996}, since $\sqrt{n}(P_n - P) = K_n(1,\cdot)$ is a continuous and linear transformation of $K_n$. It therefore suffices to prove the other direction.

    By Theorems 1.5.4 and 1.5.7 in \cite{vandervaart_wellner:1996}, there exists a semimetric $\rho$ on $\mathcal{F}$ such that $(\mathcal{F}, \rho)$ is totally bounded and the sequence $G_n$, $n \in \mathbb{N}$, is asymptotically uniformly $\rho$-equicontinuous in probability, meaning that
    \begin{equation}
        \label{eq:G_n_equicontinuous}
    \lim_{\delta \downarrow 0}\limsup_{n \to \infty}\mathbb{P}^*\left(\sup_{\rho(f,g) < \delta} |G_n(f) - G_n(g)| > \varepsilon\right) = 0
    \end{equation}
    for any $\varepsilon > 0$. We will begin by showing that $K_n$, $n \in \mathbb{N}$, is asymptotically equicontinuous in probability with respect to the metric $|s-t| + \rho(f,g)$ on $[0,1] \times \mathcal{F}$. For this, fix some $\delta > 0$ and observe that 
    \begin{align}
    \begin{split}
        \label{eq:triangle_inequality}
    \sup_{|s-t| + \rho(f,g) < \delta} |K_n(s,f) - K_n(t,g)| &\leq \sup_{0 \leq s \leq 1} \sup_{\rho(f,g) < \delta}|K_n(s,f) - K_n(s,g)| \\
    &\quad + \sup_{|s-t| < \delta} \sup_{f \in \mathcal{F}} |K_n(s,f) - K_n(t,f)|.
    \end{split}
    \end{align}
    Consider the first term on the right-hand side. Since $K_n(s,f)$ is constant in $s$ except in the points $s = k/n$, $k = 0, \ldots, n$, we can replace the supremum over $s \in [0,1]$ by a finite maximum over $k/n$, $k = 0, \ldots, n$. For $k = 0$, the difference is exactly $0$, and so
    \begin{equation}
        \label{eq:supremum_finite_maximum}
    \sup_{0 \leq s \leq 1} \sup_{\rho(f,g) < \delta}|K_n(s,f) - K_n(s,g)| = \max_{k = 1, \ldots, n} \sup_{\rho(f,g) < \delta}\left|K_n\left(k/n,f\right) - K_n\left(k/n,g\right)\right|.
    \end{equation}
    To simplify the mathematical notation, let us define the function class $\mathcal{F}_\delta = \{f-g ~|~ f,g \in \mathcal{F}, \rho(f,g) < \delta\}$, so that $\sup_{\rho(f,g) < \delta} |K_n(k/n,f) - K_n(k/n,g)| = \|K_n(k/n, \cdot)\|_{\mathcal{F}_\delta}$ by linearity of $K_n$ in its second argument. It follows from our assumptions on $\mathcal{F}$ that $\mathcal{F}_{0\delta} := (\mathcal{F}_0 - \mathcal{F}_0) \cap \mathcal{F}_\delta$ is dense in $\mathcal{F}_\delta$ with respect to pointwise convergence and has envelope function $2F$. Since
    $F \in \mathbb{L}_1(P)$ as a consequence of \eqref{eq:condDMR}, it follows from the dominated convergence theorem that
    $$
    \|K_n(k/n, \cdot)\|_{\mathcal{F}_\delta} = \|K_n(k/n, \cdot)\|_{\mathcal{F}_{0\delta}}
    $$
    for every fixed $k = 1, \ldots, n$, and the right-hand side is Borel measurable, since it is the supremum over a countable collection of Borel measurable random variables. In the same way, we can show that $\|K_n(k/n, \cdot) - K_n(j/n, \cdot)\|_{\mathcal{F}_\delta}$ is Borel measurable for any fixed $k,j = 1, \ldots, n$. This measurability is necessary to apply a variant of Ottaviani's inequality below.

By Lemma 3 in \cite{buecher:2015}, which is a version of Ottaviani's inequality for strongly mixing processes, it holds that, for any $\varepsilon > 0$ and any positive integer $q$, 
    \begin{align}
    \begin{split}
        \label{eq:ottaviani_statement}
    &\mathbb{P}\left(\max_{k = 1, \ldots, n} \|K_n(k/n, \cdot)\|_{\mathcal{F}_\delta} > 3\varepsilon\right) \left[1 - \max_{k=1, \ldots, n}\mathbb{P}\left(\|K_n(k/n, \cdot)\|_{\mathcal{F}_\delta} > \varepsilon\right)\right] \\
    &\leq \mathbb{P}\left(\|K_n(1, \cdot)\|_{\mathcal{F}_\delta} > \varepsilon\right) + 
    \mathbb{P}\left(\max_{1 \leq j < k \leq n : k-j \leq 2 q} \|K_n(k/n, \cdot) - K_n(j/n, \cdot)\|_{\mathcal{F}_\delta} > \varepsilon\right) + \left\lfloor\frac{n}{q}\right\rfloor \alpha(q) \, .
    \end{split}
    \end{align}
Since $K_n(1,\cdot) = G_n$, it immediately follows from Eq.\@ \eqref{eq:G_n_equicontinuous} that
\begin{equation}
    \label{eq:ottaviani_term_1}
\lim_{\delta \downarrow 0} \limsup_{n \to \infty} \mathbb{P}\left(\|K_n(1, \cdot)\|_{\mathcal{F}_\delta} > \varepsilon\right) = 0.
\end{equation}
Next, for any $\varepsilon >0$ fixed, we shall select $q=q_n$ in such a way that the two last terms in the right-hand side of \eqref{eq:ottaviani_statement} are converging to zero as $n$ tends to infinity. To this end, we will use the following lemma, which corresponds to Lemma 2.3 in \cite{MP:2000}.
\begin{lemma} \label{Q*}
For any nonincreasing on $(0,1)$ positive function $Q_F$ satisfying \eqref{eq:condDMR}, 
there exists  a nonincreasing and continuous on $(0, 1)$ function $Q_*$ satisfying 
\begin{equation} \label{eq:condDMR*}
\int_0^{1}  \alpha^{-1} (u) Q_*^2 (u) du < \infty  
\end{equation}
and, for all $u \in (0,1)$,
\begin{equation} \label{eq:condDMR**}
Q(u) \leq Q_* (u) \leq Q(u/2) .
\end{equation}
\end{lemma}
Recall that the sequence of strong mixing coefficients $( \alpha(n))_{n \in {\mathbb N}}$ is  extended to the continuous, nonincreasing function $\alpha ( \cdot): [0, \infty) \rightarrow (0, 1/4]$ with $\alpha (0) =1/4$ 
and $\alpha(\cdot)$ is linear on $[n, n+1]$. Note that for any $x$ in $[0, \infty)$ the quantity $ x Q_* ( \alpha (x) )  $ is continuous, nonnegative and nondecreasing.  In addition, once it becomes
positive, it is strictly increasing since $x$ is strictly increasing and $Q_* ( \alpha (x) ) $ is nondecreasing. In addition $\lim_{x \rightarrow \infty} x Q_* ( \alpha (x) ) = + \infty$. 
Consequently, for each $n \in \mathbb{N}$ there exists a unique positive
number $\theta_n$ such that 
\begin{equation} \label{eq:selectionthetan}
\theta_n Q_* ( \alpha (\theta_n) ) = \varepsilon \sqrt{n} /16 \, .
\end{equation}
There exists $n_0$ such that for $n \geq n_0$, $\theta_n \geq 1$. For $n \geq n_0$, let 
\[
q_n = \lfloor \theta_n \rfloor \text{ and } M_n = Q_* ( \alpha (\theta_n) ) \, .
\]
For any $f$ in ${\mathcal F}$, we set
\[
{\bar f}_n = f {\bf 1}_{\{ F \leq M_n \}} \text{ and } {\tilde f}_n  =  f {\bf 1}_{\{ F > M_n \}}  \, .
\]
We start by noticing that, for any $1 \leq j < k \leq n$ with $k - j \leq 2q_n$, 
\begin{align*}
|K_n(k/n,{\bar f}_n-{\bar g}_n) - K_n(j/n,{\bar f}_n-{\bar g}_n)| &= \left|\frac{1 }{\sqrt{n}} \sum_{i = j + 1}^k {\bar f}_n(X_i) - P{\bar f}_n - {\bar g}_n(X_i) + P{\bar g}_n\right| \\
&\leq \frac{8 q_n M_n}{\sqrt{n}}  \leq \varepsilon /2 \, ,
\end{align*}
where we have used \eqref{eq:selectionthetan} for the last inequality. On the other hand, for any $1 \leq j < k \leq n$, 
\[
|K_n(k/n,{\tilde f}_n-{\tilde g}_n) - K_n(j/n,{\tilde f}_n-{\tilde g}_n)| \leq  \left|\frac{2 }{\sqrt{n}} \sum_{i =  1}^n  \Big (  F(X_i){\bf 1}_{F(X_i) >M_n} +  {\mathbb E}  \big (  F(X_0){\bf 1}_{F(X_0) >M_n}  \big ) \Big ) \right| .
\]
So, overall, 
\begin{align*}
 & \mathbb{P}\left(\max_{1 \leq j < k \leq n : k-j \leq 2 q_n}  \|K_n(k/n, \cdot)  - K_n(j/n, \cdot)\|_{\mathcal{F}_\delta} > \varepsilon \right)  \\
& \quad  \leq  \mathbb{P}\left(\max_{1 \leq j < k \leq n : k-j \leq 2 q_n}  \sup_{\rho( f,g) \leq \delta} |K_n(k/n,   {\tilde f}_n -  {\tilde g}_n) - K_n(j/n,  {\tilde f}_n -  {\tilde g}_n) |  > \varepsilon /2 \right)  \\
& \quad  \leq \frac{8 \sqrt{n}}{\varepsilon}{\mathbb E}  \big (  F(X_0){\bf 1}_{F(X_0) >M_n}  \big )  \\
& \quad  \leq \frac{8 \sqrt{n}}{\varepsilon}\int_0^{\alpha(\theta_n)} Q_F (u) ~\mathrm{d}u \, .
\end{align*}
Taking into account \eqref{eq:condDMR**} and \eqref{eq:selectionthetan}, we get
\[
\sqrt{n}\int_0^{\alpha(q_n)} Q_F (u) ~\mathrm{d}u \lesssim \varepsilon^{-1} q_n Q_* ( \alpha (\theta_n) ) \int_0^{\alpha(\theta_n)} Q_* (u) ~\mathrm{d}u \lesssim  \varepsilon^{-1}   \theta_n  \int_0^{\alpha(\theta_n)} Q^2_* (u) ~\mathrm{d}u \, .
\]
Now,  \eqref{eq:condDMR*} implies that $ \theta_n  \int_0^{\alpha(\theta_n)} Q^2_* (u) \,\mathrm{d}u \rightarrow 0$, as $n \rightarrow \infty$. Consequently,
\begin{equation}
    \label{eq:ottaviani_term_2}
\mathbb{P}\left(\max_{1 \leq j < k \leq n : k-j \leq 2 l_n} \|K_n(k/n, \cdot) - K_n(j/n, \cdot)\|_{\mathcal{F}_\delta} > \varepsilon\right) \xrightarrow[n \to \infty]{} 0.
\end{equation}
Next, by using \eqref{eq:selectionthetan}, we get
\[
\left\lfloor\frac{n}{q_n}\right\rfloor \alpha(q_n)  =  \left\lfloor\frac{n M_n}{q_n M_n }\right\rfloor \alpha(q_n)   \lesssim  \varepsilon^{-1}  \sqrt{n} M_n  \alpha(q_n) 
\lesssim  \varepsilon^{-2} \theta_n M^2_n  \alpha(q_n) \lesssim  \varepsilon^{-2} \theta_n   \int_0^{\alpha(\theta_n)} Q^2_* (u) ~\mathrm{d}u \, .
\]
Hence, by \eqref{eq:condDMR*} ,
\begin{equation}
    \label{eq:ottaviani_term_3}
\left\lfloor\frac{n}{q_n}\right\rfloor \alpha(q_n) \xrightarrow[n \to \infty]{} 0.
\end{equation}

Eqs.\@ \eqref{eq:ottaviani_statement} through \eqref{eq:ottaviani_term_3} imply that
\begin{equation}
    \label{eq:ottaviani_intermediate}
\mathbb{P}\left(\max_{k = 1, \ldots, n} \|K_n(k/n, \cdot)\|_{\mathcal{F}_\delta} > 3\varepsilon\right) \leq \frac{B(n,\delta)}{1 - \max_{k=1, \ldots, n}\mathbb{P}\left\{\|K_n(k/n, \cdot)\|_{\mathcal{F}_\delta} > \varepsilon\right\}}
\end{equation}
for some function $B$ satisfying $\lim_{\delta \downarrow 0}\limsup_{n \to \infty} B(n,\delta) = 0$. Now use the identity $K_n(k/n, \cdot) = \sqrt{k/n} G_k$ and the asymptotic $\rho$-equicontinuity of $G_n$ from Eq.\@ \eqref{eq:G_n_equicontinuous} to see that there exist some $\delta_0 > 0$ and $N_0 \in \mathbb{N}$ independent of $n$ such that
\begin{equation}
    \label{eq:ottaviani_denominator_1}
\mathbb{P}\left\{\|K_n(k/n, \cdot)\|_{\mathcal{F}_\delta} > \varepsilon\right\} = \mathbb{P}\left\{\|G_k\|_{\mathcal{F}_\delta} > \varepsilon\sqrt{n/k}\right\} \leq \mathbb{P}\left\{\|G_k\|_{\mathcal{F}_\delta} > \varepsilon\right\} < 1/2
\end{equation}
for all $\delta < \delta_0$, $k > N_0$ and $n \in \mathbb{N}$. On the other hand, for any $k = 1, \ldots, N_0$, it holds that 
$$
\|K_n(k/n,\cdot)\|_{\mathcal{F}_\delta} \leq 2n^{-1/2} \sum_{i=1}^k \left\{F(X_i) + PF\right\},
$$
and so by a simple union bound and Markov's inequality
\begin{align}
\begin{split}
    \label{eq:ottaviani_denominator_2}
\mathbb{P}\left\{\|K_n(k/n, \cdot)\|_{\mathcal{F}_\delta} > \varepsilon\right\} &\leq \mathbb{P}\left\{\exists i = 1, \ldots, k : 2n^{-1/2} \left\{F(X_i) + PF\right\} > \varepsilon/k\right\} \\
&\leq k\left(\frac{\sqrt{n} \varepsilon}{2k} - PF\right)^{-1} PF \xrightarrow[n \to \infty]{} 0.
\end{split}
\end{align}
Eqs.\@ \eqref{eq:ottaviani_denominator_1} and \eqref{eq:ottaviani_denominator_2} imply that $\limsup_{n \to \infty} \max_{k=1, \ldots, n}\mathbb{P}\left\{\|K_n(k/n, \cdot)\|_{\mathcal{F}_\delta} > \varepsilon\right\} < 1/2$. The denominator in Eq.\@ \eqref{eq:ottaviani_intermediate} is therefore bounded away from $0$ for sufficiently large $n$ and sufficiently small $\delta > 0$, which together with Eq.\@ \eqref{eq:supremum_finite_maximum} implies
\begin{equation}
    \label{eq:asymp_equi_1}
\lim_{\delta \downarrow 0} \limsup_{n \to \infty} \mathbb{P}\left(\sup_{0 \leq s \leq 1} \|K_n(s, \cdot)\|_{\mathcal{F}_\delta} > 3\varepsilon\right) = 0.
\end{equation}

For the second term on the right-hand side of Eq.\@ \eqref{eq:triangle_inequality}, observe that the distribution of the random variable $\|K_n(x + s,\cdot) - K_n(x,\cdot)\|_\mathcal{F}$ does not depend on $x$, as a consequence of the strict stationarity of the sequence $(X_k)_{k \in \mathbb{N}}$. Let $0 = x_1 <  \ldots < x_{m+1} = 1$ be a partition of $[0,1]$ into $m$ intervals whose lengths are strictly smaller than $\delta$ such that $m \leq \lceil 1/\delta\rceil$. Then we can write
$$
\sup_{|s-t| < \delta} \|K_n(s,\cdot) - K_n(t,\cdot)\|_\mathcal{F} = \max_{j=1, \ldots, m} \sup_{x_j \leq s \leq x_{j+1}} \|K_n(x_j + s,\cdot) - K_n(x_j,\cdot)\|_\mathcal{F}.
$$
Using the stationarity of the increments $\|K_n(x_j + s,\cdot) - K_n(x_j,\cdot)\|_\mathcal{F}$ in $j$, a union bound argument gives us
\begin{equation}
    \label{eq:second_term_setup}
\mathbb{P}\left(\sup_{|s-t| < \delta} \|K_n(s,\cdot) - K_n(t,\cdot)\|_\mathcal{F} > 3\varepsilon\right) \leq \left\lceil\frac{1}{\delta}\right\rceil \mathbb{P}\left(\sup_{0 \leq s \leq \delta}\|K_n(s,\cdot)\|_\mathcal{F} > 3\varepsilon\right).
\end{equation}
Similar to before, the supremum of $\|K_n(s,\cdot)\|_\mathcal{F}$ taken over $0 \leq s \leq \delta$ is actually a finite maximum of $\|K_n(k/n,\cdot)\|_\mathcal{F}$ taken over $k = 1, \ldots, \lfloor n\delta\rfloor$. By Lemma 3 in \cite{buecher:2015}, for any $\varepsilon >0$ and any positive integer $q$, 
\begin{align}
    \begin{split}
        \label{eq:ottaviani_statement_second}
    &\mathbb{P}\left(\max_{k = 1, \ldots, \lfloor n\delta\rfloor} \|K_n(k/n, \cdot)\|_{\mathcal{F}} > 3\varepsilon\right) \left[1 - \max_{k = 1, \ldots, \lfloor n\delta\rfloor}\mathbb{P}\left(\|K_n(k/n, \cdot)\|_{\mathcal{F}} > \varepsilon\right)\right] \\
    &\leq \mathbb{P}\left(\|K_n(\delta, \cdot)\|_{\mathcal{F}} > \varepsilon\right) + \mathbb{P}\left(\max_{1 \leq j < k \leq \lfloor n\delta\rfloor : k-j \leq 2 q} \|K_n(k/n, \cdot) - K_n(j/n, \cdot)\|_{\mathcal{F}} > \varepsilon\right) + \left\lfloor\frac{n\delta}{q}\right\rfloor \alpha(q) .
    \end{split}
    \end{align}
    As before, for any $\varepsilon >0$, we can select $q=q_n$ in such a way that 
    \begin{equation}
        \label{eq:ottaviani_terms_23_second}
        \lim_{n \to \infty} \left\{  \mathbb{P}\left(\max_{1 \leq j < k \leq \lfloor n\delta\rfloor : k-j \leq 2 q_n} \|K_n(k/n, \cdot) - K_n(j/n, \cdot)\|_{\mathcal{F}} > \varepsilon\right)  + 
         \left\lfloor\frac{n\delta}{q_n}\right\rfloor \alpha(q_n) \right \} = 0
    \end{equation}
    for any $\delta > 0$. For the first term, we use the identity $K_n(\delta,\cdot) = \sqrt{\lfloor n\delta\rfloor/n} G_{\lfloor n\delta\rfloor}$. Since $G_n \rightsquigarrow G$ by assumption, it follows from the continuous mapping theorem and the Portmanteau theorem that
    $$
    \limsup_{n \to \infty}\mathbb{P}\left(\|K_n(\delta, \cdot)\|_{\mathcal{F}} > \varepsilon\right) \leq \mathbb{P}\left(\|G\|_{\mathcal{F}} > \varepsilon/\sqrt{\delta}\right).
    $$
    Since suprema of tight Gaussian processes have sub-Gaussian tails \citep[cf.\@ p.\@ 101 in][]{vandervaart_wellner:1996}, it follows that
    \begin{equation}
        \label{eq:ottaviani_term_1_second}
    \lim_{\delta \downarrow 0}\limsup_{n \to \infty} \left\lceil \frac{1}{\delta}\right\rceil \mathbb{P}\left(\|K_n(\delta, \cdot)\|_{\mathcal{F}} > \varepsilon\right) \leq \lim_{\delta \downarrow 0}\left\lceil \frac{1}{\delta}\right\rceil\mathbb{P}\left(\|G\|_{\mathcal{F}} > \varepsilon/\sqrt{\delta}\right) = 0.
    \end{equation}
    Combine Eqs.\@ \eqref{eq:second_term_setup} through \eqref{eq:ottaviani_term_1_second} to see that
    \begin{equation}
        \label{eq:ottaviani_intermediate_second}
    \mathbb{P}\left(\sup_{|s-t| < \delta} \|K_n(s,\cdot) - K_n(t,\cdot)\|_\mathcal{F} > 3\varepsilon\right) \leq \frac{C(n,\delta)}{1 - \max_{k = 1, \ldots, \lfloor n\delta\rfloor}\mathbb{P}\left\{\|K_n(k/n, \cdot)\|_{\mathcal{F}} > \varepsilon\right\}}
    \end{equation}
    for some function $C$ satisfying $\lim_{\delta \downarrow 0}\limsup_{n \to \infty} C(n,\delta) = 0$. As before, it remains to show that the denominator is bounded away from $0$ for sufficiently large $n$. To do this, we can use the fact that $\mathbb{P}(\|G\|_\mathcal{F} \geq \varepsilon) < 1$ by Problem A.2.3 in \cite{vandervaart_wellner:1996}, and so $\limsup_{n \to \infty} \mathbb{P}\left\{\|G_n\|_{\mathcal{F}} \geq \varepsilon\right\} < 1$ by the Portmanteau theorem, since $G_n \rightsquigarrow G$ by assumption. Using the identity $K_n(k/n, \cdot) = \sqrt{k/n} G_k$, we obtain the existence of some $N_1 \in \mathbb{N}$ independent of $n$ such that
    $$
    \mathbb{P}\left\{\|K_n(k/n, \cdot)\|_{\mathcal{F}} > \varepsilon\right\} \leq \mathbb{P}\left\{\|G_n\|_{\mathcal{F}} \geq \varepsilon\right\} < 1
    $$
    for all $k > N_1$ and $n \in \mathbb{N}$. Proceeding as before, we can now show that
    $$
    \limsup_{n \to \infty} \max_{k = 1, \ldots, \lfloor n\delta\rfloor}\mathbb{P}\left\{\|K_n(k/n, \cdot)\|_{\mathcal{F}} > \varepsilon\right\} < 1,
    $$
    which together with Eq.\@ \eqref{eq:ottaviani_intermediate_second} gives us 
    \begin{equation}
    \label{eq:asymp_equi_2}
\lim_{\delta \downarrow 0} \limsup_{n \to \infty} \mathbb{P}\left(\sup_{|s-t| < \delta} \|K_n(s,\cdot) - K_n(t,\cdot)\|_\mathcal{F} > 3\varepsilon\right) = 0.
\end{equation}

Eqs.\@ \eqref{eq:triangle_inequality}, \eqref{eq:asymp_equi_1} and \eqref{eq:asymp_equi_2} now imply that the sequence $K_n$, $n \in \mathbb{N}$, is asymptotically uniformly equicontinuous in probability with respect to the metric $|s-t| + \rho(f,g)$ on $[0,1] \times \mathcal{F}$. Furthermore, this metric turns $[0,1] \times \mathcal{F}$ into a totally bounded semimetric space, since both $[0,1]$ and $\mathcal{F}$ are totally bounded with respect to $|\cdot|$ and $\rho$, respectively. Since the sequence $K_n(s,f)$, $n \in \mathbb{N}$, is asymptotically tight in $\mathbb{R}$ for any fixed $(s,f) \in [0,1] \times \mathcal{F}$ as a consequence of the identity $K_n(s,f) = \sqrt{\lfloor ns\rfloor/n} G_{\lfloor ns\rfloor}$ and the weak convergence $G_n \rightsquigarrow G$, it follows from Theorem 1.5.7 in \cite{vandervaart_wellner:1996} that $K_n$, $n \in \mathbb{N}$, is tight in $\ell^\infty([0,1]\times\mathcal{F})$.

Now consider some $(s,f), (t,g) \in [0,1] \times \mathcal{F}$ and assume without loss of generality that $s \leq t$. We can write
$$
K_n(t,g) = K_n(s,g) + \frac{1}{\sqrt{n}}\sum_{i=\lfloor ns\rfloor + 1}^{\lfloor nt\rfloor} g(X_i) - Pg =: K_n(s,g) + R_n.
$$
Now, by Rio's covariance inequality \citep[see Theorem 1.1 in][]{rio:2017}, 
\begin{align*}
|\mathrm{Cov}\{K_n(s,h), R_n\}| &\leq \frac{1}{n} \sum_{i=1}^{\lfloor ns\rfloor} \sum_{j=\lfloor ns\rfloor +1}^{\lfloor nt\rfloor} |\mathrm{Cov}\{h(X_i), g(X_j)\}| \\
&\leq   \frac{4}{n} \sum_{i=1}^{\lfloor ns\rfloor} \sum_{j=\lfloor ns\rfloor +1}^{\lfloor nt\rfloor}  \int_0^{\alpha(j-i)} Q_{|h(X_0)|}(u)  Q_{|g(X_0)|}(u) ~\mathrm{d}u 
\\
& \leq   \frac{4}{n} 
\sum_{k=1}^n k  \int_0^{\alpha(k)} Q_F^2(u) ~\mathrm{d}u  \, , 
\end{align*}
which tends to $0$ as $n \to \infty$ by using condition \eqref{eq:condDMR} and Kronecker's lemma. Consequently,
$$
\mathrm{Cov}\{K_n(s,f), K_n(t,g)\} = \mathrm{Cov}\{K_n(s,f), K_n(s,g)\} + o(1) = (s \land t) \mathrm{Cov}\{G_n(f), G_n(g)\} + o(1)
$$
for any $(s,f), (t,g) \in [0,1] \times \mathcal{F}$. Next, we note that for any $m \in \mathbb{N}$ and $(s_j, f_j) \in [0,1] \times \mathcal{F}$, $j = 1, \ldots, m$, by Theorem 4 in \cite{MPU:1997}, under \eqref{eq:condDMR}, 
$$
[K_n(s_j, f_j)]_{j = 1, \ldots, m} \rightsquigarrow [K(s_j,f_j)]_{j = 1, \ldots, m}
$$
in $\mathbb{R}^m$ as $n \to \infty$. Together with the asymptotic tightness of $K_n$, $n \in \mathbb{N}$, which we have already established, it follows from Theorem 1.5.4 in \cite{vandervaart_wellner:1996} that $K_n \rightsquigarrow K$ in $\ell^\infty([0,1] \times \mathcal{F})$ as $n \to \infty$, and that $K$ is tight.
\end{proof}

\subsection{Proofs for the Weighted Empirical Process}

In the following, we shall also require the concept of the Hardy-Krause variation $\|z\|_{\mathrm{HK}}$ of a multivariate function $z$. Its definition, however, is somewhat complicated, and we do not give it here, instead referring to the exposition in \cite{aistleitner_dick:2015}. For our purposes, it suffices to note that the Hardy-Krause variation of a function $z : [0,1]^d \to \mathbb{R}$ is a certain multivariate generalisation of the total variation of a univariate function. In fact, completely monotone functions in $d$ variables are to functions of bounded Hardy-Krause variation what non-decreasing functions in one variable are to functions of bounded total variation: A function $z : [0,1]^d \to \mathbb{R}$ is of bounded Hardy-Krause variation if and only if it can be written as $z = z^+ - z^-$ for two completely monotone functions $z^+$ and $z^-$. Functions of bounded Hardy-Krause variation allow for a Lebesgue-Stieltjes type theory of integration. Any function $z : [0,1]^d \to \mathbb{R}$ which is of bounded Hardy-Krause variation and right-continuous in every argument uniquely determines a signed Borel measure $\mu$ through the identity $z(x) = \mu([0,x])$. One then defines
$$
\int f(x) ~\mathrm{d}z(x) = \int f ~\mathrm{d}\mu.
$$
For details, we again refer to \cite{aistleitner_dick:2015}. Similar to the integration by parts formula in the univariate case,
$$
\int_a^b f(x) ~\mathrm{d}g(x) = f(b+)g(b+) - f(a-)g(a-) - \int_a^b g(x) ~\mathrm{d}f(x),
$$
one has a corresponding identity in the Hardy-Krause-type theory of integration \citep[][]{radulovic_etal:2017}. The following lemma is built on this multivariate integration by parts formula.

\begin{lemma}
  \label{lem:monotone_inequality}
    Suppose that $q : [0,1]^d \to [0,\infty)$ is completely monotone and right-continuous in every argument, $q > 0$ on $(0,1]^d$, and that $q(x_1, \ldots, x_d) = 0$ whenever $x_j = 0$ for some $j = 1,\ldots, d$. Let $z : [0,1]^d \to \mathbb{R}$ be a right-continuous function of bounded Hardy-Krause variation such that $z(0) = 0$. Assume that $\int 1/q(s) ~\mathrm{d}z(s) < \infty$. Then there exists a constant $K_d$ depending only on the dimension $d$ such that
    $$
    \sup_{t \in (0,t_0]} \left|\frac{z(t)}{q(t)}\right| < K_d \sup_{t \in (0,t_0]} \left|\int_{(0,t]} \frac{1}{q(s)} ~\mathrm{d}z(s)\right|
    $$
    for every $n \in \mathbb{N}$ and any $t_0 \in (0,1]^d$.
\end{lemma}
\begin{proof}
    Our proof closely follows that of Inequality A.2.11 in \cite{shorack_wellner:1986}. By Theorems 2 and 3 in \cite{aistleitner_dick:2015}, there exist two non-negative completely monotone functions $z^+$ and $z^-$ such that $z = z^+ - z^-$ and
    \begin{equation}
        \label{eq:z_jordan}
    \int f ~\mathrm{d}z = \int f ~\mathrm{d}z^+ - \int f ~\mathrm{d}z^-
    \end{equation}
    for any measurable function $f$. Define the functions $v^+$ and $v^-$ by
    $$
    v^{\pm}(t) = \int_{(0,t]} \frac{1}{q(s)} ~\mathrm{d}z^\pm(s).
    $$
    It is not hard to prove that $v^+$ and $v^-$ are completely monotone and right-continuous and so they are the distribution functions of two finite Borel measures $\mu^+$ and $\mu^-$. Similarly, the functions $z^+$ and $z^-$ are the distribution functions of two finite Borel measures $\nu^+$ and $\nu^-$ by Theorem 3 in \cite{aistleitner_dick:2015}. By construction, it holds that $\mu^\pm \ll \nu^\pm$ with Radon-Nikodým derivative $\mathrm{d}\mu^\pm / \mathrm{d}\nu^\pm = 1/q$. On the other hand, since $q > 0$, it also holds that $\nu^\pm \ll \mu^\pm$, and Problem 33 d) in Chapter 6 of \cite{royden:1968} implies that $\mathrm{d}\nu^\pm / \mathrm{d}\mu^\pm = q$. Therefore,
    $$
    z^\pm(t) = \nu^\pm([0,t]) = \int_{(0,t]} q(s) ~\mathrm{d}v^\pm(s),
    $$
    which also implies
    \begin{equation}
        \label{eq:z_identity_1}
    z(t) = z^+(t) - z^-(t) = \int_{(0,t]} q(s) ~\mathrm{d}(v^+ - v^-)(s).
    \end{equation}
    Write $v = v^+ - v^-$. Since $v^+$ and $v^-$ are completely monotone, they are also of bounded Hardy-Krause variation, and so is $v$. For $I \subseteq \{1, \ldots, d\}$ and $s,t \in [0,1]^d$ write $s_I : t_{-I}$ to denote the vector $x = (x_1, \ldots, x_d)$ defined by $x_j = s_j$ if $j \in I$ and $x_j = t_j$ if $j \notin I$. For a function $f : [0,1]^d \to \mathbb{R}$, write $f_{I,t} : (0_I,t_I] \to \mathbb{R}$, $f_{I,t}(s_I) = f(s_I : t_{-I})$. By Theorem 15 in \cite{radulovic_etal:2017}, we have
    \begin{equation}
        \label{eq:z_identity_2}
    \int_{(0,t]} q(s) ~\mathrm{d}v(s) = q(t)v(t) + \sum_{\emptyset \neq I \subseteq \{1, \ldots, d\}} (-1)^{\# I} \int_{(0_I,t_I]} v_{I,t}(s_I-) ~\mathrm{d}q_{I,t}(s_I),
    \end{equation}
    where we write $(0_I,1_I] = \prod_{i \in I} (0,t_i]$, and $v_{I,t}(s_I-)$ denotes the left-sided limit of $v^\pm_{I,t}$. By a simple analytical argument it holds that
    \begin{equation}
        \label{eq:z_identity_3}
    \left|\int_{(0_I,t_I]} v_{I,t}(s_I-) ~\mathrm{d}q_{I,t}(s_I)\right| \leq \|q_{I,t}\|_{\mathrm{HK}}\sup_{s \in (0_I, t_I]} |v_{I,t}(s_I-)| \leq \|q_{I,t}\|_{\mathrm{HK}}\sup_{s \in (0,t]} |v(s)|.
    \end{equation}
    Furthermore, it is not difficult to verify that $\|q_{I,t}\|_{\mathrm{HK}} \leq \|q_{|(0,t]}\|_{\mathrm{HK}}$, where $q_{|(0,t]}$ denotes the restriction of $q$ to $(0,t]$. This can either be seen directly from the definition of the Hardy-Krause variation \citep[see][]{aistleitner_dick:2015}, or by invoking Lemma 4.5 in \cite{pausinger_svane:2015} in combination with Theorem 4.1 in \cite{aistleitner_etal:2017}. Intuitively, since $\|\cdot\|_{\mathrm{HK}}$ measures the variation of a function, we can only increase this norm by going from $q_{I,t}$ to $q_{|(0,t]}$, because in the latter function we allow all coordinates to vary, instead of just those coordinates indexed in $I$. But because $q$ is completely monotone by assumption, it also holds that
    \begin{equation}
        \label{eq:z_identity_4}
    \|q_{|(0,t]}\|_{\mathrm{HK}} \leq c_d \sup_{s \in (0,t]} |q_{|(0,t]}| = c_d q(t)
    \end{equation}
    for some constant $c_d$ depending only on $d$ \citep[this follows directly from the definition of the Hardy-Krause variation; see for instance Section 2 in][]{aistleitner_dick:2015}. Combining Eqs.\@ \eqref{eq:z_identity_1} through \eqref{eq:z_identity_4}, we get
    $$
    |z(t)| \leq q(t)|v(t)| + q(t)\left(2^d - 1\right) c_d\sup_{s \in (0,t]} |v(s)| \leq q(t) \left\{1 + \left(2^d - 1\right)c_d\right\} \sup_{s \in (0,t]} |v(s)| .
    $$
    Dividing by $q(t)$ and taking the supremum over all $t \in (0,t_0] \subseteq (0,1]^d$ gives us 
    $$
    \sup_{t \in (0,t_0]} \left|\frac{z(t)}{q(t)}\right| \leq \left\{1 + \left(2^d - 1\right)c_d\right\} \sup_{t \in (0,t_0]}\sup_{s \in (0,t]} |v(s)| = \left\{1 + \left(2^d - 1\right)c_d\right\} \sup_{t \in (0,t_0]} |v(t)|,
    $$
    which proves our claim because
    $$
    v(t) = v^+(t) - v^-(t) = \int_{(0,t]} \frac{1}{q(s)} ~\mathrm{d}z^+(s) - \int_{(0,t]} \frac{1}{q(s)} ~\mathrm{d}z^-(s) = \int_{(0,t]} \frac{1}{q(s)} ~\mathrm{d}z(s)
    $$
    by Eq.\@ \eqref{eq:z_jordan}.
\end{proof}

\begin{lemma}
\label{lem:bracketing_number_weighted}
    Let $\mathcal{F}$ be the class of all indicator functions $\textbf{1}_{(0,x]}$, $x \in [0,1]^d$, and $w : (0,1]^d \to [0,\infty)$ a function. Let $w \mathcal{F} = \{wf ~|~ f \in \mathcal{F}\}$. If $P$ is a probability measure on $(0,1]^d$ and $w \in \mathbb{L}_2(P)$, then
    $$
    N_{[\,]}\left(\varepsilon, w\mathcal{F}, \|\cdot\|_2\right) \lesssim \left(\frac{P\left(w^2\right)}{\varepsilon}\right)^{2d},
    $$
    where $\lesssim$ is hiding a constant depending only on $d$.
\end{lemma}
\begin{proof}
    Fix some $\varepsilon > 0$ and set $\delta = \varepsilon / P(w^2)$. Define a second probability measure $Q$ on $(0,1]^d$ by $\mathrm{d}Q = [w^2 / P(w^2)] ~\mathrm{d}P$, and let $[l_i, u_i]$, $i = 1, \ldots, N$ be a collection of $\delta$-brackets of $\mathcal{F}$ with respect to $\|\cdot\|_{2,Q}$, the norm on $\mathbb{L}_2(Q)$. Then the weighted brackets $w \cdot [l_i, u_i]$, $i = 1, \ldots, N$, cover $w \mathcal{F}$, and furthermore
    $$
    \int (w u_i - wl_i)^2 ~\mathrm{d}P = \int w^2 (u_i - l_i)^2 ~\mathrm{d}P = P\left(w^2\right)\int (u_i - l_i)^2 ~\mathrm{d}Q \leq \delta P\left(w^2\right) = \varepsilon.
    $$
    Thus, the weighted brackets are $\varepsilon$-brackets for $w \mathcal{F}$ with respect to $\|\cdot\|_{2,P}$, the norm on $\mathbb{L}_2(P)$, and our claim follows since $N \lesssim \delta^{-2d}$ by standard arguments.
\end{proof}

\begin{lemma}
\label{lem:general_weighted}
    Suppose that $q : [0,1]^d \to [0,\infty)$ is completely monotone and right-continuous in every argument, $q > 0$ on $(0,1]^d$, and that $q(x_1, \ldots, x_d) = 0$ whenever $x_j = 0$ for some $j = 1,\ldots, d$. Define the function classes $\mathcal{F} = \{{\bf 1}_{[0,x]} ~|~ x \in [0,1]^d\}$ and $\mathcal{F}/q = \{f/q ~|~ f \in \mathcal{F}\}$. Let $(X_k)_{k \in \mathbb{N}}$ be a strictly stationary sequence of random variables with values in $(0,1]^d$ and marginal distribution $P$. Let $G_n$ be the corresponding empirical process \eqref{def:empirical}, and assume that $1/q \in \mathbb{L}_2(P)$. Let $G \in \ell^\infty(\mathcal{F})$ and $G' \in \ell^\infty(\mathcal{F}/q)$ be two tight processes such that $G_n \rightsquigarrow G$ in $\ell^\infty(\mathcal{F})$ and $G_n \rightsquigarrow G'$ in $\ell^\infty(\mathcal{F}/q)$. Let $\rho$ be a semimetric defined on $\mathcal{F}/q$ such that
    \begin{enumerate}
        \item $\mathcal{F}/q$ is $\rho$-totally bounded,
        \item almost all sample paths of $G'$ are uniformly $\rho$-continuous, and
        \item\label{it:rho_condition} If $x_k$ is a sequence in $(0,1]^d$ such that $x_{k,i} \to 0$ as $k \to \infty$ for at least one coordinate $x_{k,i}$, then $\rho(0, {\bf 1}_{[0,x_k]}/q) \to 0$ as $k \to \infty$.
    \end{enumerate}
      Finally, define the processes $Z, Z_n \in \ell^\infty([0,1]^d)$ by $Z_n(x) = G_n({\bf 1}_{[0,x]})/q(x)$ and $Z(x) = G({\bf 1}_{[0,x]})/q(x)$, where we use the convention $0/0 = 0$. Then $Z_n \rightsquigarrow Z$ in $\ell^\infty([0,1]^d)$.
\end{lemma}
\begin{proof}
    Since $q > 0$ on $(0,1]^d$, marginal convergence of $Z_n$ follows from the continuous mapping theorem \citep[Theorem 1.3.6 in][]{vandervaart_wellner:1996} and the assumption that $G_n \rightsquigarrow G$ in $\ell^\infty(\mathcal{F})$. It therefore suffices to prove asymptotic tightness of $Z_n$, $n \in \mathbb{N}$.

    For this, let $\varepsilon, \eta > 0$ be arbitrary but fixed. Consider some $\gamma > 0$ whose precise value will be determined later. Define the sets $I_1, \ldots, I_d$ by $I_j = \{x \in [0,1]^d ~|~ x_j \leq \gamma\}$. By Lemma \ref{lem:monotone_inequality} it holds that
    \begin{equation}
        \label{eq:Z_n_I_j}
    \|Z_n\|_{I_j} = \sup_{x \in I_j}\left|\frac{G_n(x)}{q(x)}\right| \lesssim \sup_{x \in I_j}\left|\int_{(0,x]} \frac{1}{q(s)} ~\mathrm{d}G_n(s)\right| = \sup_{x \in I_j}\left|G_n(\textbf{1}_{(0,x]}/q)\right|,
    \end{equation}
    where $\lesssim$ is hiding a constant depending only on $d$.

    Since $G_n \rightsquigarrow G'$ in $\ell^\infty(\mathcal{F}/q)$ and almost all sample paths of $G'$ on $\mathcal{F}/q$ are uniformly $\rho$-continuous, it follows from Theorems 1.5.4 and 1.5.7 as well as Addendum 1.5.8 in \cite{vandervaart_wellner:1996} that $G_n$, $n \in \mathbb{N}$, is asymptotically uniformly $\rho$-equicontinuous in probability as a sequence in $\ell^\infty(\mathcal{F}/q)$, which means (by definition) that there exists some $\delta > 0$ such that 
    \begin{equation}
        \label{eq:Gn_tight}
    \limsup_{n \to \infty} \mathbb{P}^*\left(\sup_{x,y : \rho(\textbf{1}_{[0,x]}/q,\textbf{1}_{[0,y]}/q) < \delta} |G_n(\textbf{1}_{[0,x]}/q) - G_n(\textbf{1}_{[0,y]}/q)| > \varepsilon/2\right) < \eta/2.
    \end{equation}
    Now by Assumption \ref{it:rho_condition} we may choose $\gamma > 0$ used in the construction of the sets $I_j$ sufficiently small that $\rho(0, \textbf{1}_{[0,x]}/q) < \delta$ for all $x \in I_j$. Furthermore, recall that the empirical process $G_n$ is based on observations in $(0,1]^d$, which does not include the origin. This implies that $G_n(\textbf{1}_{[0,x]}/q) = G_n(\textbf{1}_{(0,x]}/q)$ and $G_n(\textbf{1}_{[0,0]}/q) = 0$ (following our convention that $0/0 = 0$), so that
    \begin{align*}
    &\mathbb{P}^*\left(\max_{j=1, \ldots, d} \sup_{x \in I_j}\left|G_n(\textbf{1}_{(0,x]}/q)\right| > \varepsilon/2\right) \\
    &\leq \mathbb{P}^*\left(\sup_{x,y : \rho(\textbf{1}_{[0,x]}/q,\textbf{1}_{[0,y]}/q) < \delta} |G_n(\textbf{1}_{[0,x]}/q) - G_n(\textbf{1}_{[0,y]}/q)| > \varepsilon/2\right) .
    \end{align*}
    From the triangle inequality and Eqs.\@ \eqref{eq:Z_n_I_j} and \eqref{eq:Gn_tight}, we therefore see that
    \begin{equation}
        \label{eq:border_partition}
    \limsup_{n \to \infty} \mathbb{P}^*\left(\max_{j=1, \ldots, d}\sup_{x,y \in I_j} \left|Z_n(x) - Z_n(y)\right| > \varepsilon\right) < \eta/2.
    \end{equation}

    We claim that $q$ is bounded away from $0$ on $(\gamma,1]^d$. To see this, observe that complete monotonicity of $q$ implies monotonicity in every coordinate, which in turn implies that $q(\gamma, \ldots, \gamma) \leq q(x)$ for any $x \in (\gamma,1]^d$. If $q$ were not bounded away from $0$ on $(\gamma,1]^d$, this would then also imply that $q(\gamma, \ldots, \gamma) = 0$, which is a contradiction to our assumption that $q > 0$ on $(0,1]^d$. Thus, $q$ must be bounded away from $0$ on $(\gamma,1]^d$. Consequently, the map
    \begin{align*}
    \ell^\infty(\mathcal{F}) &\to \ell^\infty\left((\gamma,1]^d\right), \\
    T &\mapsto T/q
    \end{align*}
    is continuous. Therefore, if $Z_n^{(\gamma)}$ is the restriction of $Z_n$ to $(\gamma,1]^d$, we find that $Z_n^{(\gamma)} \rightsquigarrow Z^{(\gamma)}$ in $\ell^\infty((\gamma,1]^d)$ by the continuous mapping theorem \citep[Theorem 1.3.6 in][]{vandervaart_wellner:1996}, where $Z^{(\gamma)} = G/q$ on $(\gamma,1]^d$. Furthermore, since the original limit $G$ is tight, $Z^{(\gamma)}$ is also tight since continuous images of compact sets are compact. By Theorem 1.5.4 in \cite{vandervaart_wellner:1996}, this implies that $Z_n^{(\gamma)}$, $n \in \mathbb{N}$, is asymptotically tight. We may therefore find a finite partition $\mathcal{T}$ of $(\gamma,1]^d$ such that
    $$
    \limsup_{n \to \infty}\mathbb{P}^*\left(\sup_{T \in \mathcal{T}} \sup_{x,y \in T} \left|Z_n^{(\gamma)}(x) - Z_n^{(\gamma)}(y)\right| > \varepsilon\right) < \eta/2.
    $$
    After adding the sets $I_1, \ldots, I_d$ to the partition $\mathcal{T}$ and using the fact that $Z_n^{(\gamma)} = Z_n$ on any $T \in \mathcal{T}$, we may then construct a second partition $\mathcal{S}$ such that 
    $$
    \limsup_{n \to \infty}\mathbb{P}^*\left(\sup_{S \in \mathcal{S}} \sup_{x,y \in S} \left|Z_n(x) - Z_n(y)\right| > \varepsilon\right) < \eta
    $$
    by Eq.\@ \eqref{eq:border_partition} and a simple union bound. We have already established marginal convergence of $Z_n$, which in particular implies marginal asymptotic tightness. Hence, the sequence of non-restricted processes $Z_n$, $n \in \mathbb{N}$, is asymptotically tight by another application of Theorem 1.5.6 in \cite{vandervaart_wellner:1996}, which by Theorem 1.5.4 in the same reference implies that $Z_n \rightsquigarrow Z$ for some tight process $Z \in \ell^\infty\left([0,1]^d\right)$. The identity $Z = G/q$ follows because this is the form of the finite dimensional marginals, which uniquely determine the distribution of a tight Borel process by Lemma 1.5.3 in \cite{vandervaart_wellner:1996}.
\end{proof}

\begin{proof}[Proof of Theorem \ref{thm:weighted}]
    By Corollary \ref{cor:empirical_process_corollary}, it holds that $G_n \rightsquigarrow G$ in $\ell^\infty(\mathcal{F})$. Furthermore, by that same corollary and Lemma \ref{lem:bracketing_number_weighted}, we also have $G_n \rightsquigarrow G'$ in $\ell^\infty(\mathcal{F}/q)$, for another tight mean-zero Gaussian process $G' \in \ell^\infty(\mathcal{F}/q)$ with the same covariance function $\Gamma$. Let $\rho$ be the intrinsic covariance semimetric generated by $G'$, i.e.\@ the semimetric on $\mathcal{F}/q$ defined by
    $$
    \rho^2(f,g) = \mathrm{Var}\left\{G'(f) - G'(g)\right\} = \Gamma(f-g, f-g).
    $$
    Since $G'$ is Gaussian and tight, we know that $\mathcal{F}/q$ is $\rho$-totally bounded and that almost all sample paths of $G'$ are uniformly $\rho$-continuous \citep[Example 1.5.10 in][]{vandervaart_wellner:1996}. Finally, from the specific form of the covariance function $\Gamma$ and a standard covariance inequality \citep[e.g.\@ Theorem 3.7 in][]{bradley_vol_1}, it holds for any $2 < s < p$ that
    $$
    \rho(0, \textbf{1}_{[0,x]}/q) = \lim_{n \to \infty} \frac{1}{n} \sum_{i,j=1}^n \mathrm{Cov}\{\textbf{1}_{[0,x]}(X_i)/q(X_i), \textbf{1}_{[0,x]}(X_j)/q(X_j)\} \lesssim \|\textbf{1}_{[0,x]}(X_1)/q(X_1)\|_s^2,
    $$
    where $\lesssim$ hides some constant depending on $s$ and the mixing coefficients $\alpha(n)$, $n \in \mathbb{N}$. Now use Hölder's inequality and the fact that $X_1$ is supported on $(0,1]^d$ to see that the right-hand side converges to $0$ if we let any coordinate of $x$ tend to $0$. Our claim now follows from Lemma \ref{lem:general_weighted}.
\end{proof}

\begin{proof}[Proof of Corollary \ref{cor:weighted_sequential}]
    Let $\mathcal{F}$ be the class of functions of the form $\textbf{1}_{[0,x]}/q(x)$, $x \in [0,1]^d$. We have already established that $F = 1/q$ is an envelope function of $\mathcal{F}$. Since $q$ is right-continuous by assumption, $\mathcal{F}$ contains a countable subset $\mathcal{F}_0$ which is dense in $\mathcal{F}$ with respect to pointwise convergence; namely, all elements of $\mathcal{F}$ which correspond to some $x \in ([0,1] \cap \mathbb{Q})^d$. Furthermore, $q$ is Borel measurable because it is right-continuous (or because it is completely monotone, which also implies Borel measurability). Our claim will therefore follow from Theorems \ref{thm:kiefer_equivalence} and \ref{thm:weighted} if we can show that the integrability condition \eqref{eq:condDMR} is satisfied with $F = 1/q$. But this follows from the assumption that $(X_k)_{k \in \mathbb{N}}$ is strictly stationary and geometrically $\alpha$-mixing, and that $1/q \in {\mathbb L}_p(P)$ for some $p > 2$. See, for instance, Eq.\@ (1.25b) in \cite{rio:2017}.
\end{proof}

\section*{Funding}
Marius Kroll is supported by the Deutsche Forschungsgemeinschaft (DFG, German Research Foundation; Project-ID 520388526; TRR 391: Spatio-temporal Statistics for the Transition of Energy and Transport).

\bibliographystyle{abbrvnat}
\bibliography{empirical_process_bib}
\end{document}